\documentclass{amsart}
\usepackage[utf8]{inputenc}
\usepackage{xcolor}
\usepackage{mathrsfs}
\usepackage{amsbsy}
\usepackage{amstext}
\usepackage{amsthm}
\usepackage{amssymb}
\usepackage{geometry}
\usepackage[unicode=true,
 bookmarks=false,
 breaklinks=false,pdfborder={0 0 1},backref=false,colorlinks=false]
 {hyperref}

\makeatletter
\numberwithin{equation}{section}
\numberwithin{figure}{section}

\usepackage{xcolor}
\usepackage{tikz}
\usetikzlibrary{arrows.meta,positioning}
\usepackage{enumitem}

\author[Kao]{Lien-Yung Kao}

\address{George Washington University, Washington, D.C. 20052, lkao@gwu.edu}

\thanks{Kao was partially supported by the Simons Foundation (Gift No.~956047) and by the National Science Foundation under Award No.~2441413. Also, parts of this work were done during his visit to the National Center for Theoretical Sciences (NCTS) in Taiwan.}

\makeatletter
\AtBeginDocument{%
  \theoremstyle{plain}%
  \@ifundefined{thm}{\newtheorem{thm}{Theorem}[section]}{}%
  \@ifundefined{lem}{\newtheorem{lem}[thm]{Lemma}}{}%
  \@ifundefined{prop}{\newtheorem{prop}[thm]{Proposition}}{}%
  \@ifundefined{cor}{\newtheorem{cor}[thm]{Corollary}}{}%
  \theoremstyle{remark}%
  \@ifundefined{rem}{\newtheorem{rem}[thm]{Remark}}{}%
  \@ifundefined{rem*}{\newtheorem*{rem*}{Remark}}{}%
  \theoremstyle{plain}%
  \numberwithin{thm}{section}%
}
\makeatother

\theoremstyle{plain}

\newtheorem{thmx}{Theorem}
\newtheorem{corx}[thmx]{Corollary}

\let\oldtocsection=\tocsection
\let\oldtocsubsection=\tocsubsection
\let\oldtocsubsubsection=\tocsubsubsection

\renewcommand{\tocsection}[2]{\hspace{0em}\oldtocsection{#1}{#2}}
\renewcommand{\tocsubsection}[2]{\hspace{1em}\oldtocsubsection{#1}{#2}}
\renewcommand{\tocsubsubsection}[2]{\hspace{2em}\oldtocsubsubsection{#1}{#2}}

\newcommand{\vertiii}[1]{{\left\vert\kern-0.25ex\left\vert\kern-0.25ex\left\vert #1
    \right\vert\kern-0.25ex\right\vert\kern-0.25ex\right\vert}}

\newcounter{notes}

\def\bb #1{\mathbb{#1}}
\def\bf #1{\mathbf{#1}}

\def\rm #1{\mathrm{#1}}
\def\sf #1{\mathsf{#1}}

\def\ul #1{\underline{#1}}

\providecommand{\corollaryname}{Corollary}
\providecommand{\lemmaname}{Lemma}
\providecommand{\propositionname}{Proposition}
\providecommand{\remarkname}{Remark}
\providecommand{\theoremname}{Theorem}

\newtheorem{symbolicA}{Theorem}

\newtheorem{symbolicB}{Corollary}

\newtheorem{symbolicC}{Theorem}

\newtheorem{symbolicD}{Corollary}

\newtheorem{symbolicE}{Corollary}

\makeatother

\providecommand\theoremname{Theorem}
\theoremstyle{plain}
\newtheorem{thm}{\protect\theoremname}[section]
\providecommand\remarkname{Remark}
\theoremstyle{remark}
\newtheorem{rem}[thm]{\protect\remarkname}
\providecommand\propositionname{Proposition}
\theoremstyle{plain}
\newtheorem{prop}[thm]{\protect\propositionname}
\providecommand\lemmaname{Lemma}
\newtheorem{lem}[thm]{\protect\lemmaname}
\providecommand\definitionname{Definition}
\theoremstyle{definition}
\newtheorem{defn}[thm]{\protect\definitionname}
\providecommand\examplename{Example}
\newtheorem{example}[thm]{\protect\examplename}
\providecommand\corollaryname{Corollary}
\theoremstyle{plain}
\newtheorem{cor}[thm]{\protect\corollaryname}
\theoremstyle{remark}
\newtheorem*{rem*}{\protect\remarkname}
\begin{document}
\title[Limit Theorems for cusped Hitchin representations]{The Correlation Number and Limit Theorems for Cusped Hitchin Representations}
\dedicatory{Dedicated to Richard Sharp on the occasion of his 60th birthday}
\begin{abstract}
We establish local limit theorems for pairs of length functions associated
with cusped Hitchin representations, a higher-rank generalization
of geometrically finite hyperbolic surfaces with cusps. We obtain
a local large-deviation asymptotic and a local central limit theorem
for simultaneous length counts. The simultaneous length count has
an exponential term governed by the correlation number and a polynomial
factor of $t^{-3/2}$. This asymptotic holds uniformly on compact
intervals of admissible slopes.
\end{abstract}

\maketitle
\tableofcontents{}

\section{Introduction}

Let $\Gamma<\mathrm{PSL}(2,\mathbb{R})$ be a non-elementary, torsion-free,
geometrically finite Fuchsian group which is not convex cocompact.
A representation $\rho:\Gamma\to\mathrm{PSL}(d,\mathbb{R})$ is\textit{
cusped Hitchin} if there exists a continuous, $\rho$-equivariant,
positive map from the limit set $\Lambda(\Gamma)$ to the space of
complete flags in $\mathbb{R}^{d}$. Fix a nonzero positive linear
combination $\phi$ of the simple roots of $\mathrm{PSL}(d,\mathbb{R})$.
The associated \textit{length function} is $\ell^{\phi}_{\rho}(\gamma)=\phi\bigl(\lambda(\rho(\gamma))\bigr)$,
where $\lambda$ denotes the Jordan projection. This length depends
only on the conjugacy class $[\gamma]$.

For example, when $d=2$, cusped Hitchin representations are cusped
Fuchsian representations. For such a representation, the classical
hyperbolic translation length of a hyperbolic element $\gamma\in\Gamma$
is given by the unique simple root $\phi(x_{1},x_{2})=x_{1}-x_{2}$:
$\ell^{\phi}_{\rho}(\gamma)=\log\lambda_{1}-\log\lambda_{2}=2\log\lambda_{1}$,
where $\lambda_{1}$ and $\lambda_{2}=\lambda^{-1}_{1}$ are the larger
and smaller eigenvalue moduli of any matrix in $\mathrm{SL}(2,\mathbb{R})$
representing $\rho(\gamma)$.

In this paper, motivated by the classical prime orbit theorem and
related questions on the counting and distribution of closed orbits
(see the \hyperref[sec:historical-remarks]{Historical Remarks} subsection
for an extended discussion), we study the simultaneous distribution
of the length functions associated with two cusped Hitchin representations
$\rho,\eta:\Gamma\to\mathrm{PSL}(d,\mathbb{R})$. We assume throughout
that $\eta$ is conjugate in $\mathrm{PGL}(d,\mathbb{R})$ to neither
$\rho$ nor its dual $\rho^{*}$, where $\rho^{*}(\gamma)=(\rho(\gamma)^{-1})^{\top}$.

For a prescribed length functional $\phi$, the \textit{Manhattan
curve} $\mathcal{C}^{\phi}(\rho,\eta)$ encodes geometric and dynamical
information about the pair $(\rho,\eta)$ \cite{BCKMcounting,KMcorrleation}.
Under the independence hypothesis used in this paper, the curve is
real analytic and strictly convex. We call a slope $m$ admissible
if it is the slope of a normal line to $\mathcal{C}^{\phi}(\rho,\eta)$,
and we denote the interval of admissible slopes by $\mathcal{S}^{\phi}(\rho,\eta)$.
See Remark \ref{rem:hitchinpotential}(4) for the precise definition.

The curve meets the first coordinate axis at $(h^{\phi}_{\rho},0)$,
where $h^{\phi}_{\rho}$ is the $\phi$-\textit{topological entropy}
of $\rho$. The slope of the normal line at this point is the \textit{pressure
intersection} $I^{\phi}(\rho,\eta)$; see \cite[Corollaries 1.3-1.4]{BCKMcounting}.
In what follows, we omit the superscript $\phi$ whenever no ambiguity
arises.

For each $m\in\mathcal{S}(\rho,\eta)$, we write $H_{(\rho,\eta)}(m)$
for the \textit{correlation number} of the pair at slope $m$. On
the slopes covered by \cite[Theorem 1.6]{KMcorrleation} this number
gives the exponential growth rate of the simultaneous length counts.
The precise definitions of the curve, admissible slopes, and the correlation
number are given in Section \ref{sec:manhattan-admissible-slopes}.

An element $\gamma\in\Gamma$ is called \textit{hyperbolic} if it
has two distinct fixed points on $\partial\mathbb{H}^{2}$ and is
called \textit{primitive} if $\gamma\neq g^{j}$ for any $g\in\Gamma$
and integer $j\ge2$. For a bounded rectangle $R=(\alpha_{1},\beta_{1})\times(\alpha_{2},\beta_{2})$
with $\alpha_{i}<\beta_{i}$, and an admissible slope $m$, we define
the \textit{simultaneous length count} by 
\[
N(t,m;R)=\#\{[\gamma]\text{ primitive hyperbolic}:\ (\ell^{\phi}_{\rho}(\gamma),\ell^{\phi}_{\eta}(\gamma))\in t(1,m)+R\}.
\]
We also write $R_{\rho}(t)$ for the set of primitive hyperbolic conjugacy
classes with $\ell^{\phi}_{\rho}(\gamma)\le t$.

The results of Bray, Canary, Kao, and Martone \cite[Corollaries 1.3 and 1.6]{BCKMcounting}
give orbital interpretations of the topological entropy and the pressure
intersection. The entropy $h_{\rho}$ governs the growth of the $\phi$-length
spectrum:
\[
\#R_{\rho}(t)\sim\frac{e^{h_{\rho}t}}{th_{\rho}}\qquad\text{as }t\to\infty.
\]
Here and throughout, $A(t)\sim B(t)$ means that $A(t)/B(t)\to1$
as $t\to\infty$. The pressure intersection $I(\rho,\eta)$ is the
limiting average of the ratio of the two lengths:
\[
I(\rho,\eta)=\lim_{t\to\infty}\frac{1}{\#R_{\rho}(t)}\sum_{[\gamma]\in R_{\rho}(t)}\frac{\ell^{\phi}_{\eta}(\gamma)}{\ell^{\phi}_{\rho}(\gamma)}.
\]

For simultaneous length counts, Kao and Martone \cite[Theorem 1.6]{KMcorrleation}
showed that the correlation number $H_{(\rho,\eta)}(m)$ gives the
exponential growth rate of the number of conjugacy classes whose two
lengths lie near $(t,mt)$, for the slopes covered by their theorem.
Their Theorem~6.1 gives a symbolic counting asymptotic on each fixed initial cylinder. In this paper, we remove the cylinder restriction
and obtain a full asymptotic for the simultaneous length count, uniformly
on compact intervals of admissible slopes.
\begin{thmx}[Local limit theorem for large deviations]
\label{thm:global-asymptotic} Let $\Gamma<\mathrm{PSL}(2,\mathbb{R})$
be a torsion-free geometrically finite Fuchsian group which is not
convex cocompact. Let $\rho,\eta:\Gamma\to\mathrm{PSL}(d,\mathbb{R})$
be cusped Hitchin representations such that $\eta$ is conjugate in
$\mathrm{PGL}(d,\mathbb{R})$ to neither $\rho$ nor $\rho^{*}$,
and let $\phi$ be a nonzero positive linear combination of the simple
roots of $\mathrm{PSL}(d,\mathbb{R})$. Let $J\subset\mathcal{S}(\rho,\eta)$
be a compact interval and let $R$ be a bounded rectangle with nonempty
interior. There are positive constants $K_{m}(R)$, continuous in
$m$, such that 
\[
\sup_{m\in J}\left|t^{3/2}e^{-tH_{(\rho,\eta)}(m)}N(t,m;R)-K_{m}(R)\right|\longrightarrow0.
\]
\end{thmx}

\begin{rem}
\ \begin{enumerate}

\item \cite[Theorem 6.1]{KMcorrleation} gives an asymptotic of order
$e^{tH_{\mathbf{f}}(m)}t^{-3/2}$ for the weighted symbolic count in the two length
windows when the initial cylinder is fixed. Since the cusped setting involves
countably many cylinders, these estimates cannot be summed directly
without additional control of the cylinder tails. Consequently, the
geometric result in \cite[Theorem 1.6]{KMcorrleation} gives the exponential
growth rate, whereas the precise counting asymptotic of Theorem \ref{thm:global-asymptotic}
requires the summable bounds established here.

\item The asymptotic in Theorem~\ref{thm:global-asymptotic} is
unchanged if one counts all hyperbolic conjugacy classes instead of
only primitive ones. The same applies to Corollary~\ref{thm:LDP},
Theorem~\ref{thm:CLT}, and Corollaries~\ref{cor:CLT-ordinary-geom}
and~\ref{cor:weighted-geom} below. See Lemma~\ref{lem:proper-powers}
for detailed discussions.

\end{enumerate}
\end{rem}

Following Lalley \cite{Lalley:1987df} and Babillot--Ledrappier \cite{Babillot:1998kh},
we use the simultaneous counting asymptotic in Theorem \ref{thm:global-asymptotic}
to quantify deviations from the typical slope $m_{0}=I(\rho,\eta)$.
We normalize the count in the translated window $t(1,m)+R$ by the
number of primitive hyperbolic conjugacy classes with $\rho$-length
at most $t$. The difference of the two exponential growth rates defines
the \textit{local rate function}
\[
\mathcal{I}(m)=h_{\rho}-H_{(\rho,\eta)}(m)\ge0,\qquad m\in\mathcal{S}(\rho,\eta),
\]
and vanishes only at $m_{0}=I(\rho,\eta)$ by
Lemma~\ref{lem:H_m'=00003D000026H_m''}. Combining Theorem \ref{thm:global-asymptotic}
with the one-variable counting asymptotic in \cite[Corollary 1.3]{BCKMcounting}
gives the following local large-deviation asymptotic for the normalized
count.
\begin{corx}[Local large-deviation asymptotic]
\label{thm:LDP} Under the hypotheses of Theorem~\ref{thm:global-asymptotic},
let $J\subset\mathcal{S}(\rho,\eta)$ be a compact interval. For $m\in J$,
\[
\frac{N(t,m;R)}{\#R_{\rho}(t)}\sim h_{\rho}K_{m}(R)t^{-1/2}e^{-t\mathcal{I}(m)}.
\]
The convergence is uniform for $m\in J$. 
\end{corx}

We also obtain a local central limit theorem for simultaneous length
counts which, to our knowledge, is new even for pairs of cusped hyperbolic
surfaces. It follows from Theorem \ref{thm:global-asymptotic} by
a Taylor expansion of the correlation number at the pressure intersection
$m_{0}=I(\rho,\eta)$.
\begin{thmx}[Local central limit theorem]
\label{thm:CLT} Assume the hypotheses of Theorem~\ref{thm:global-asymptotic},
and put $m_{0}=I(\rho,\eta)$. There is a constant $V>0$, depending
only on $(\rho,\eta,\phi)$, such that for every $L<\infty$, 
\[
N(t,m_{0}+y/\sqrt{t};R)\sim K_{m_{0}}(R)\frac{e^{h_{\rho}t}}{t^{3/2}}e^{-y^{2}/(2V)}\quad\text{uniformly for }|y|\le L.
\]

\end{thmx}

Combining the local central limit theorem above with the counting
asymptotic in \cite[Corollary 1.3]{BCKMcounting}, we obtain the following
central limit theorem.

\begin{corx}[Central limit theorem]
\label{cor:CLT-ordinary-geom} Under the same hypotheses, let $m_{0}$
and $V$ be as in Theorem~\ref{thm:CLT}. For fixed $\alpha<\beta$
and every bounded interval $B\subset\mathbb{R}$, 
\[
\frac{\#\left\{ [\gamma]\text{ primitive hyperbolic}:\ \ell^{\phi}_{\rho}(\gamma)-t\in(\alpha,\beta),\ \frac{\ell^{\phi}_{\eta}(\gamma)-m_{0}\ell^{\phi}_{\rho}(\gamma)}{\sqrt{t}}\in B\right\} }{\#\{[\gamma]\text{ primitive hyperbolic}:\ \ell^{\phi}_{\rho}(\gamma)-t\in(\alpha,\beta)\}}\longrightarrow\frac{1}{\sqrt{2\pi V}}\int_{B}e^{-y^{2}/(2V)}\,dy.
\]
\end{corx}

As another immediate consequence of Theorem \ref{thm:global-asymptotic},
we obtain the following weighted form of the orbital counting asymptotic.

\begin{corx}[Weighted ratio asymptotic]
\label{cor:weighted-geom} Assume the hypotheses of Theorem~\ref{thm:global-asymptotic}.
Let $J\subset\mathcal{S}(\rho,\eta)$ be a compact interval and let
$R$ be a bounded rectangle with nonempty interior. For $m\in J$,
\[
\sum_{\substack{[\gamma]\text{ primitive hyperbolic}\\
(\ell^{\phi}_{\rho}(\gamma),\ell^{\phi}_{\eta}(\gamma))\in t(1,m)+R
}
}\frac{\ell^{\phi}_{\eta}(\gamma)}{\ell^{\phi}_{\rho}(\gamma)}\sim mK_{m}(R)\frac{e^{tH_{(\rho,\eta)}(m)}}{t^{3/2}}.
\]
The convergence is uniform for $m\in J$. 
\end{corx}

\subsection*{Symbolic Version}

As in the previous works \cite{Kao:2018th,Kao:2019tr,BCK-2019,BCKMcounting,KMcorrleation},
we use a symbolic approach to study these geometric problems. In this
subsection, we state the symbolic counterparts of the preceding geometric
results. We introduce the necessary dynamical terminology here and
defer the precise definitions to Section \ref{sec:Background-in-Thermodynamic}.

Let $\Gamma<\mathrm{PSL}(2,\mathbb{R})$ be a non-elementary torsion-free
geometrically finite Fuchsian group which is not convex cocompact.
Using the \textit{conical limit set} $\Lambda_{c}(\Gamma)$, one can
associate to the recurrent part of the geodesic flow on $T^{1}(\Gamma\backslash\mathbb{H}^{2})$
a topologically mixing, one-sided countable state Markov shift $(\Sigma^{+},\sigma)$
with the BIP property. We use the coding of Dal'bo-Peign\'e \cite{Dalbo:1996wh}
in the infinite-area case and Ledrappier--Sarig \cite{Ledrappier:2008wq},
inspired by Stadlbauer \cite{Stadlbauer:2004va}, in the finite-area
case.

Roughly speaking, once we have a symbolic coding for $\Gamma$, we can
use the Busemann cocycles of the cusped Hitchin representations
$\rho,\eta\colon\Gamma\to\mathrm{PSL}(d,\mathbb{R})$ to construct roof
functions on the same shift $\Sigma^{+}$. For a nonzero positive linear
combination $\phi$ of the simple roots of $\mathrm{PSL}(d,\mathbb{R})$, we
denote the resulting roof functions by $\tau^{\phi}_{\rho}$ and
$\tau^{\phi}_{\eta}$. Their periodic sums recover the higher-rank lengths
$\ell^{\phi}_{\rho}$ and $\ell^{\phi}_{\eta}$, respectively.
See Section~\ref{sec:Background-in-Geometry} for details of the construction.

As established in \cite{BCKMcounting,KMcorrleation},
these functions are locally H\"older continuous, have strong entropy
gaps at infinity, satisfy $\|\tau^{\phi}_{\rho}-\tau^{\phi}_{\eta}\|_{\infty}<\infty$,
and are independent in the sense of \cite[Section 2.2]{KMcorrleation}.
We fix locally Hölder representatives $f,g$ cohomologous to these
roofs, respectively, with $f,g\ge c>0$ and $\|f-\tau^{\phi}_{\rho}\|_{\infty},\;\|g-\tau^{\phi}_{\eta}\|_{\infty}<\infty$,
as in \cite[Lemma 3.2(1)]{BCKMcounting}. They retain the properties
above.

Let $P$ denote the topological pressure on $\Sigma^{+}$. For the
fixed pair $\mathbf{f}=(f,g)$, the open domain $-D$ consists
of the pairs $(a,b)$ with $a+b>d(f)$ and $\inf_{\Sigma^{+}}(af+bg)>0$,
where $d(f)$ is the critical exponent of the one-cylinder series for $f$.
See Section~\ref{sec:transfer-operators}. On this domain we define the symbolic
\textit{Manhattan curve}
\[
\mathcal{C}(\mathbf{f})=\{(a,b)\in-D:P(-af-bg)=0\}.
\]
The domain $D$ allows the Manhattan curve $\mathcal{C}(\mathbf{f})$
to extend beyond both axis intercepts. We write $\mathcal{S}(\mathbf{f})$
for the set of slopes of the normals to $\mathcal{C}(\mathbf{f})$.
By strict convexity, each $m\in\mathcal{S}(\mathbf{f})$ determines
a unique point $(a_{m},b_{m})$ on the curve at which the normal has
slope $m$; see Section \ref{sec:manhattan-admissible-slopes}.

The\textit{ entropy of $f$}, denoted by $h_{f}$, is the unique number
satisfying $P(-h_{f}f)=0$. Let $\mu$ be the equilibrium state of
$-h_{f}f$. The \textit{pressure intersection} is
\[
I(f,g)=\frac{\int g\,d\mu}{\int f\,d\mu}.
\]
For $m\in\mathcal{S}(\mathbf{f})$, let $\mu_{m}$ be the equilibrium
state of $-a_{m}f-b_{m}g$. The \textit{correlation number} and \textit{variance
parameter} are
\[
H_{\mathbf{f}}(m)=a_{m}+mb_{m},\qquad V_{m}=\frac{\operatorname{Var}(g-mf,\mu_{m})}{\int f\,d\mu_{m}}>0.
\]
Here $\operatorname{Var}$ denotes (asymptotic) variance, as defined
in Section \ref{sec:transfer-operators}.
\begin{rem}
The coding identifies the ergodic sums of $f,g$ over a period with
the corresponding geometric $\phi$-lengths for $\rho$ and $\eta$,
respectively. Moreover, we have
\[
h_{\rho}=h_{f},\quad I(\rho,\eta)=I(f,g),\quad H_{(\rho,\eta)}(m)=H_{\mathbf{f}}(m).
\]
In particular, the constant in Theorem~\ref{thm:CLT} is $V=V_{m_{0}}$,
where $m_{0}=I(\rho,\eta)=I(f,g)$. These identifications follow from
\cite[Corollaries 1.3--1.6]{BCKMcounting} and the coding and roof
construction in \cite[Theorems 7.1--7.2]{KMcorrleation}. See Section
\ref{subsec:Coding} for more details. 
\end{rem}

Fix an admissible slope $m\in\mathcal{S}(\mathbf{f})$. Let $R=(\alpha_{1},\beta_{1})\times(\alpha_{2},\beta_{2})$
be a bounded rectangle and $\mathbf{T}:=(T_{1},T_{2})\in\mathbb{R}^{2}_{>0}$,
for any $n\in\bb Z_{>0}$, we define 
\[
\mathcal{M}(n,\mathbf{T};\mathbf{f},R):=\left\{ \underline{x}\in\mathrm{Fix}^{n}:\ S_{n}\mathbf{f}(\underline{x})\in\mathbf{T}+R\right\} 
\]
and 
\[
\mathcal{M}(n,t):=\mathcal{M}(n,t;f,m,R):=\mathcal{M}(n,(t,mt);{\bf f},R)
\]
where ${\rm {Fix}^{n}}$ is the set of \emph{$n$-periodic words}
of $\Sigma^{+}$ and $S_{n}{\bf f}$ denotes the pair of \emph{$n$-th
ergodic sums} of ${\bf f}$, that is 
\[
S_{n}{\bf f}(\ul x):=\left(\sum^{n}_{k=1}f(\sigma^{k-1}(\ul x)),\sum^{n}_{k=1}g(\sigma^{k-1}(\ul x))\right).
\]

The first goal of this article is to study the growth rate as $t$
goes to infinity of 
\[
M(t;{\bf f,m,R):=\sum_{n}\frac{1}{n}\#\mathcal{M}(n,t;{\bf f,m,R)}}.
\]
Let 
\[
K_{m}(R):=\frac{1}{\sqrt{2\pi V_{m}}}\int^{\beta_{1}}_{\alpha_{1}}e^{a_{m}v_{1}}\,dv_{1}\cdot\int^{\beta_{2}}_{\alpha_{2}}e^{b_{m}v_{2}}\,dv_{2}
\]
where $V_{m}=-1/H_{\mathbf{f}}''(m)$. 

With this notation in place, we can state the following symbolic version
of the local limit theorem for large deviations.
\begin{symbolicA}[Local limit theorem for large deviations]
\label{thm:global-counting-M} For the geometric coding and length
describing roof functions specified above, let $J\subset\mathcal{S}({\bf f})$
be a compact interval. Then 
\[
M(t;{\bf f},m,R)\sim\frac{e^{tH_{\mathbf{f}}(m)}}{t^{3/2}}K_{m}(R)
\]
uniformly for $m\in J$. That is, 
\[
\lim_{t\to\infty}\sup_{m\in J}\left|t^{3/2}e^{-tH_{\mathbf{f}}(m)}M(t;{\bf f},m,R)-K_{m}(R)\right|=0.
\]
\end{symbolicA}

\begin{rem}
The count $\ensuremath{M(t;\mathbf{f},\mathbf{m},R)}$ includes contributions
from proper iterates of primitive periodic orbits: if $x\in\operatorname{Fix}^{n}$,
then $x\in\operatorname{Fix}^{jn}$ for every $j\ge2$. By Lemma \ref{lem:proper-powers},
these contributions are negligible. Hence the same asymptotic holds
for the primitive orbit count.
\end{rem}

Combining Theorem \ref{thm:global-counting-M} with the orbit-counting
asymptotic for $f$ in \cite[Theorem A]{BCKMcounting}, we obtain
the following local large-deviation asymptotic.
\begin{symbolicB}[Local large-deviation asymptotic]
\label{cor:LD-symbolic} Under the hypotheses of Theorem~\ref{thm:global-counting-M},
let $J\subset\mathcal{S}(\mathbf{f})$ be a compact interval. For
$m\in J$, 
\[
\frac{M(t;\mathbf{f},m,R)}{{\displaystyle \sum_{n\ge1}\frac{1}{n}\#\{\underline{x}\in\mathrm{Fix}^{n}:S_{n}f(\underline{x})\le t\}}}\sim h_{f}K_{m}(R)t^{-1/2}e^{-t\mathcal{I}(m)},\qquad\mathcal{I}(m)=h_{f}-H_{\mathbf{f}}(m).
\]
The convergence is uniform for $m\in J$. 
\end{symbolicB}

The following is the symbolic version of the local central limit theorem,
obtained from Theorem \ref{thm:global-counting-M} by a Taylor expansion
of $H_{\mathbf{f}}$ at $m_{0}=I(f,g)$.
\begin{symbolicC}[Local central limit theorem]
\label{thm:CLT-symbolic} For the geometric coding and length describing
roof functions specified above, and let $m_{0}=I(f,g)$ and $V=V_{m_{0}}$.
For each $L<\infty$, 
\[
M(t;\mathbf{f},m_{0}+y/\sqrt{t},R)\sim K_{m_{0}}(R)\frac{e^{h_{f}t}}{t^{3/2}}e^{-y^{2}/(2V)},\qquad\text{uniformly for }|y|\le L.
\]
\end{symbolicC}

Summing the asymptotic in Theorem \ref{thm:CLT-symbolic} over adjacent
windows and comparing the resulting Riemann sum with the one-variable
orbit-counting asymptotic yields the following central limit theorem.
See more details in Corollary \ref{cor:ordinary-clt}.

For fixed $\alpha<\beta$, write 
\[
M_{f}(t,\alpha,\beta):=\sum_{n\ge1}\frac{1}{n}\#\{\ul x\in\mathrm{Fix}^{n}:S_{n}f(\ul x)-t\in(\alpha,\beta)\}.
\]

\begin{symbolicD}[Central limit theorem]
\label{cor:CLT-ordinary-symbolic} For the geometric coding and roofs
above, put $m_{0}=I(f,g)$ and $V=V_{m_{0}}$. For fixed $\alpha<\beta$,
let $B\subset\mathbb{R}$ be a bounded interval. We have as $t\to\infty$
\[
\frac{\sum_{n\geq1}\frac{1}{n}\#\left\{ \ul x\in\mathrm{Fix}^{n}:\ S_{n}f(\ul x)-t\in(\alpha,\beta),\ \frac{S_{n}g(\ul x)-m_{0}S_{n}f(\ul x)}{\sqrt{t}}\in B\right\} }{M_{f}(t,\alpha,\beta)}\longrightarrow\frac{1}{\sqrt{2\pi V}}\int_{B}e^{-y^{2}/(2V)}\,dy.
\]
\end{symbolicD}

Here and throughout, $A=O_{K}(s)$ means that $|A|\le C_{K}|s|$ in
the indicated range for some constant $C_{K}>0$ depending only on
$K$. On the counting window, $S_{n}g/S_{n}f=m+O_{J,R}(t^{-1})$ for
all sufficiently large $t$, uniformly in $m\in J$. Since $\int g\,d\mu_{m}/\int f\,d\mu_{m}=m$,
Theorem \ref{thm:global-counting-M} immediately yields the following
weighted counting asymptotic.

\begin{symbolicE}[Weighted ratio asymptotic]
\label{thm:eq-dist}Under the hypotheses of Theorem~\ref{thm:global-counting-M},
use the same geometric roof functions $f=\tau^{\phi}_{\rho}$ and
$g=\tau^{\phi}_{\eta}$. Let $J\subset\mathcal{S}(\mathbf{f})$ be
a compact interval and let $R$ be a bounded rectangle with nonempty
interior. For $m\in J$, 
\[
\sum_{n\ge1}\frac{1}{n}\sum_{\underline{x}\in\mathcal{M}(n,t)}\frac{S_{n}g(\underline{x})}{S_{n}f(\underline{x})}\sim\frac{\int g\,d\mu_{m}}{\int f\,d\mu_{m}}\,\frac{e^{tH_{\mathbf{f}}(m)}}{t^{3/2}}K_{m}(R).
\]
The convergence is uniform for $m\in J$. 
\end{symbolicE}

The symbolic coding identifies ergodic sums over a period with the
corresponding geometric lengths. The contribution from counting primitive
orbits at multiples of their least periods is negligible, so the symbolic
asymptotics give the corresponding geometric asymptotics for primitive
conjugacy classes. We prove the symbolic results in Section \ref{rem:orbit-weights}.

\subsection*{Historical remarks}\label{sec:historical-remarks}

\subsubsection*{Prime orbit theorems and equidistribution}

Orbital distribution has long been a central theme in ergodic geometry.
We first recall the compact and convex cocompact settings. For compact
hyperbolic surfaces, Huber \cite{Huber:1959ed} used the spectrum of the
Laplacian to count closed geodesics. Margulis \cite{Margulis:1970gj} used
mixing to treat compact manifolds of variable negative curvature. The
prime orbit theorem for Axiom A flows was proved by Parry and Pollicott
\cite{ParryPollicott1983} using transfer operators and dynamical zeta
functions. For suspension flows, Lalley \cite{Lalley:1989jm} gave a
renewal-theoretic approach to counting and equidistribution. The passage
to higher rank can also be made through geodesic flows. Sambarino
\cite{Sambarino:2014jv} used thermodynamic formalism for reparametrized
flows to count periods of convex representations.
For Anosov groups, Edwards, Lee, and Oh \cite{edwards2023} combined
Patterson--Sullivan theory with local mixing to obtain counting and
equidistribution in affine symmetric spaces. Burger, Landesberg, Lee,
and Oh \cite{BurgerLandesbergLeeOh2023} established a higher-rank
version of the Hopf--Tsuji--Sullivan dichotomy. For further references
on counting and equidistribution in this setup, see the introduction to
\cite{BCKMcounting}.

\subsubsection*{Joint distribution and homology}

The problem considered here concerns the joint distribution of several
quantities measured along the same closed orbit. We follow Lalley
\cite{Lalley:1987df}, who used symbolic dynamics and Laplace--Fourier analysis
to count closed orbits whose periods and orbit integrals lie in prescribed
windows. Sharp \cite{Sharp:1992Constraints} also used symbolic dynamics and
gave a new proof using dynamical $L$-functions and a Tauberian argument.

A related problem that has also been extensively studied is to count closed
geodesics in a prescribed homology class. Phillips and Sarnak
\cite{PhillipsSarnak1987} and Katsuda and Sunada \cite{KatsudaSunada1988}
treated constant negative curvature, while Lalley \cite{Lalley:1989eh} and
Pollicott \cite{Pollicott1991Homology} treated variable negative curvature.
Building on \cite{Lalley:1989eh,Katsuda:1990uf}, Sharp \cite{Sharp:1993Homology}
obtained fixed-class asymptotics for homologically full Anosov flows.

The form of the constraint matters in the Fourier analysis. For homology,
the Fourier variable ranges over a compact torus, while for
$\mathbb R^d$-valued orbit integrals it ranges over $\mathbb R^d$.
Babillot and Ledrappier \cite{Babillot:1998kh} treated both constraints in a
common framework. For homology counts, Anantharaman \cite{Anantharaman:2000jq}
and Pollicott and Sharp \cite{PollicottSharp:2001Homology} used Dolgopyat
estimates to obtain asymptotic expansions. Anantharaman showed that the odd
powers of $T^{-1/2}$ vanish, and Kotani \cite{Kotani2001Homology} described
how the coefficients depend on the homology class.

\par\medskip
\noindent\textit{Periodic-orbit central limit theorem.}\par\nopagebreak

Lalley \cite{Lalley:1987df} also derived a periodic-orbit central limit theorem
from his local limit theorem. Under additional hypotheses on the flow,
Cantrell and Sharp \cite{CantrellSharp2021} used Dolgopyat's transfer-operator
estimates to give a direct proof for H\"older observables with positive
variance.

\subsubsection*{Correlations of length spectra}

For simultaneous length counts, Schwartz and Sharp \cite{Schwartz:1993ty}
applied Lalley's theorem to pairs of hyperbolic structures on a closed
surface. The connection with the Manhattan curve goes back to Burger
\cite{Burger:1993wb}, who introduced the curve for pairs of convex cocompact
representations into rank-one isometry groups and used Patterson--Sullivan
theory to show that it is $C^1$. For pairs of hyperbolic structures, Sharp
\cite{Sharp:1998if} used thermodynamic formalism to prove real analyticity
and to express the correlation number in terms of the curve. Glorieux
\cite{Glorieux17} used the same formalism to relate slope-dependent growth
rates to the curve. Dai and Martone \cite{Dai} extended the correlation
results to convex projective surfaces and Hitchin representations by
applying the Lalley--Sharp counting theorem to reparametrized flows.

More recently, Chow and Oh \cite{chow2023jordan} used Patterson--Sullivan
measures and higher-rank local mixing to obtain counting asymptotics for
Jordan and Cartan projections in tubes for Zariski-dense Anosov subgroups.
This gives, in particular, local counting asymptotics for joint length
spectra of convex cocompact representations into rank-one groups. Counting
in hypertubes allows them to treat multiple correlations for higher-rank
Anosov representations \cite{ChowOh:2025Multiple}. In the presence of cusps,
we ask for a local large-deviation asymptotic that is uniform over a range
of slopes.

\subsubsection*{Counting in the presence of cusps}

For geometrically finite manifolds, Roblin \cite{Roblin:2003vz} used
Patterson--Sullivan theory and mixing to count closed geodesics and study
their equidistribution. To treat weighted counts, Paulin, Pollicott, and
Schapira \cite{Pollicott:2012ud} developed the corresponding theory using
Gibbs measures. Beyond the geometrically finite setting, Schapira and Tapie
\cite{SchapiraTapie2021Counting} proved weighted equidistribution and exact
counting asymptotics for primitive closed geodesics meeting a fixed compact
set. Under strong positive recurrence, Velozo
\cite{Velozo2017EntropyAtInfinity} obtained a weighted counting asymptotic
for closed geodesics meeting a relatively compact open set. Beyond smooth manifolds, Dilsavor and Thompson
\cite{DilsavorThompson2025Gibbs} used weighted Patterson densities to construct
Gibbs measures for $\mathrm{CAT}(-1)$ geodesic flows. More recently,
Climenhaga, Thompson, and Wang \cite{ClimenhagaThompsonWang2026} used
specification to obtain counting bounds and equidistribution for periodic
orbits of noncompact flows.

Cusps also affect the distribution of closed geodesics in homology. In
finite volume, Epstein \cite{Epstein:1987Homology} and Sharp
\cite{Sharp:2004FiniteAreaHomology} used the Selberg trace formula, with
Sharp obtaining estimates uniform in the homology class for surfaces.
Babillot and Peign\'e \cite{Babillot:2000fv} used symbolic coding and
dynamical zeta functions to treat certain infinite-volume manifolds.

To study higher-rank groups with cusps, one can use the
Patterson--Sullivan theory for transverse groups developed by Canary,
Zhang, and Zimmer \cite{canary2023pattersonsullivan}. For relatively
Anosov groups, Kim and Oh \cite{KimOhRelativelyAnosov} proved finiteness
and mixing of the Bowen--Margulis--Sullivan measures on the associated
flow spaces. In this setting there are also counting and equidistribution
results for periods \cite{blayac2024GPScounting} and orbital counting
asymptotics \cite{CanaryZhangZhuZimmerOrbital}.

For cusped Hitchin representations, Bray, Canary, Kao, and Martone
\cite{BCKMcounting} applied renewal theory for countable Markov shifts to
obtain counting and equidistribution for a single length function.
More recently, Kim, Oh, and Pan \cite{KimOhPan:2026LocalMixing} used a
coding adapted to the cusps and spectral estimates to prove local mixing
for cusped positive representations, and deduced counting asymptotics
for group orbits in symmetric spaces.

For pairs of cusped Hitchin representations, Kao and Martone
\cite{KMcorrleation} obtained the exponential growth rate and a
fixed-cylinder asymptotic. Here we use the coding and the common cusp
estimates to sum over all cylinders and obtain an asymptotic uniform on
compact intervals of admissible slopes.

This brief account reflects the limits of the author's knowledge, and many
relevant works have undoubtedly been omitted.

\subsection*{Outline of the paper and main steps}

Section \ref{sec:Background-in-Thermodynamic} introduces the thermodynamic
terminology and tools used throughout the paper, particularly the
results established in \cite{KMcorrleation}. Section \ref{sec:Background-in-Geometry}
recalls the symbolic coding and its relevant properties. In Section
\ref{sec:Main-Results}, we prove the symbolic local limit theorems,
from which the main geometric results follow through the coding. Appendix
\ref{sec:A-uniform-version} establishes a compact-uniform version
of an asymptotic counting estimate in \cite{KMcorrleation}. Since
its proof largely follows the original argument, we present it separately
in the appendix.

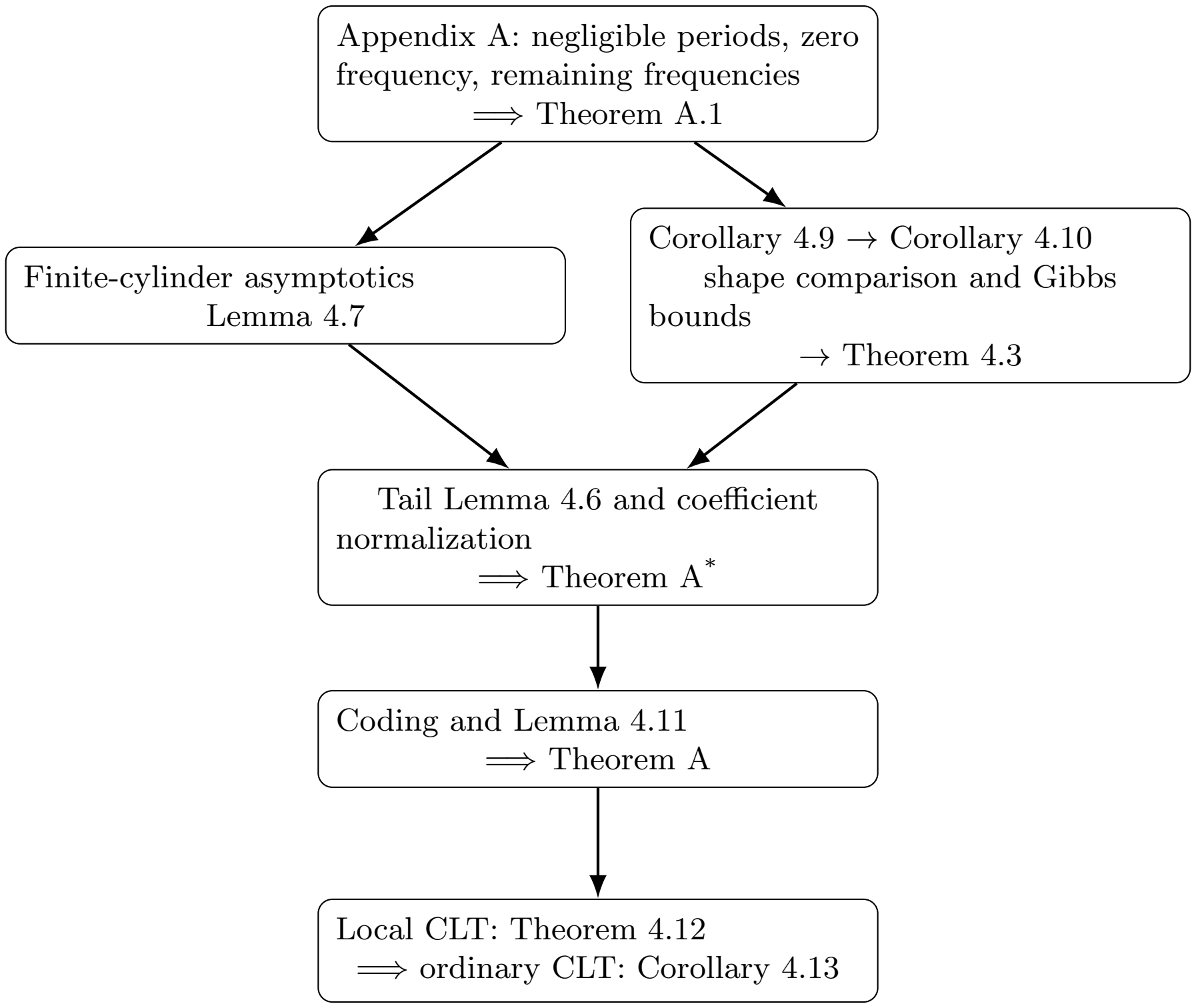
\begin{figure}[!htbp]\centering
\begin{tikzpicture}[>=Latex,every node/.style={font=\small,align=center},box/.style={draw=black,rounded corners,inner sep=5pt,text width=5.2cm},arr/.style={->,black,thick}]
\node[box] (app) at (0,0) {Appendix A: negligible periods, zero frequency, remaining frequencies\newline $\Longrightarrow$ Theorem~\ref{thm:A1}};
\node[box] (local) at (-3.1,-2.2) {Finite-cylinder asymptotics\newline Lemma~\ref{lem:finitecore-2}};
\node[box] (sum) at (3.1,-2.2) {Corollary~\ref{thm:uniform-bound-S(f)} $\to$ Corollary~\ref{cor:shifted-window}\newline shape comparison and Gibbs bounds\newline $\to$ Theorem~\ref{thm:W-summability}};
\node[box] (global) at (0,-4.6) {Tail Lemma~\ref{lem:finitecore-1} and coefficient normalization\newline $\Longrightarrow$ Theorem~\ref{thm:global-counting-M}};
\node[box] (geom) at (0,-6.6) {Coding and Lemma~\ref{lem:proper-powers}\newline $\Longrightarrow$ Theorem~\ref{thm:global-asymptotic}};
\node[box] (clt) at (0,-8.7) {Local CLT: Theorem~\ref{thm:local-clt}\newline $\Longrightarrow$ ordinary CLT: Corollary~\ref{cor:ordinary-clt}};

\draw[arr] (app)--(local);\draw[arr] (app)--(sum);
\draw[arr] (local)--(global);\draw[arr] (sum)--(global);
\draw[arr] (global)--(geom);\draw[arr] (geom)--(clt);
\end{tikzpicture}
\caption{Dependencies among the main results.}\label{fig:proof-dependencies}\end{figure}

To clarify the relationships among the main results and the lemmas
used in their proofs, see Figure \ref{fig:proof-dependencies}.

\subsection*{Acknowledgements}

The author presented some of these results at the conference celebrating
Richard Sharp's 60th birthday and thanks the audience for their questions
and comments. The author thanks Richard Sharp and Giuseppe Martone for their
helpful suggestions on the draft and is particularly grateful to Richard
Sharp for his support and inspiring mathematics.

\subsection*{AI declaration}

The author wrote the initial draft without AI assistance. During
revision, the author used OpenAI's ChatGPT to check mathematical
arguments, identify errors, and suggest corrections. The author also
used ChatGPT to revise parts of the exposition and to help
find and check references. The author verified the mathematical
arguments and references in the final manuscript and takes
responsibility for its content.

\section{Background in Thermodynamic Formalism}\label{sec:Background-in-Thermodynamic}

For background on thermodynamic formalism for countable state Markov
shifts, we refer to the monograph of Mauldin and Urbański \cite{Mauldin:2003dn}
and the lecture notes of Sarig \cite{Sarig:2009wta}, which serve
as our main references for the foundational results used below. We
follow the notation and conventions of \cite{BCKMcounting,KMcorrleation}.

\subsection{Markov shifts and potentials}

Let $\mathcal{A}$ be a countable alphabet and let $T=(t_{ab})_{a,b\in\mathcal{A}}$
be a matrix with entries in $\{0,1\}$. The associated one-sided Markov
shift is 
\[
\Sigma^{+}=\{x=(x_{n})_{n\ge1}\in\mathcal{A}^{\mathbb{Z}_{>0}}:t_{x_{n}x_{n+1}}=1\text{ for all }n\ge1\},
\]
 with the left shift $\sigma(x_{1},x_{2},\ldots)=(x_{2},x_{3},\ldots)$.

The shift is \textit{topologically mixing} if, for any $a,b\in\mathcal{A}$,
there exists $N(a,b)$ such that, for every $n\ge N(a,b)$, some $x\in\Sigma^{+}$
satisfies $x_{1}=a$ and $x_{n}=b$. It has the \textit{big images
and pre-images property}, abbreviated BIP, if there is a finite set
$\mathcal{B}\subset\mathcal{A}$ such that, for every $a\in\mathcal{A}$,
there are $b_{p},b_{s}\in\mathcal{B}$ with $t_{b_{p}a}=t_{ab_{s}}=1$.
Throughout this section, $(\Sigma^{+},\sigma)$ is a topologically
mixing countable state Markov shift with BIP.

We equip $\Sigma^{+}$ with the classic word distance metric $d(x,y)=e^{-\inf\{n\ge1:x_{n}\ne y_{n}\}},\qquad d(x,x)=0.$
For an admissible word $(a_{1},\ldots,a_{k})$, its \textit{$k$-cylinder}
is $[a_{1},\ldots,a_{k}]=\{x\in\Sigma^{+}:x_{i}=a_{i},\ 1\le i\le k\}.$
We denote the collection of $k$-cylinders by $\Lambda_{k}$ and write
$\operatorname{Fix}^{n}=\{x\in\Sigma^{+}:\sigma^{n}x=x\}$.

A \textit{potential} is a continuous function $u:\Sigma^{+}\to\mathbb{K}$,
where $\mathbb{K}=\mathbb{R}$ or $\mathbb{C}$. Its $n$th \textit{Birkhoff
sum} is denoted by $S_{n}u(x)=\sum^{n-1}_{j=0}u(\sigma^{j}x).$ We
use the following regularity condition. For a given $\beta>0$, a
potential $u$ is \textit{locally $\beta$-H\"older continuous} if
there is $C>0$ such that 
\[
|u(x)-u(y)|\le Cd(x,y)^{\beta}\qquad\text{provided }x_{1}=y_{1}
\]
We simply say \textit{locally H\"older continuous} when the exponent
$\beta$ need not be specified. We also set 
\[
\operatorname{var}_{k}(u)=\sup\{|u(x)-u(y)|:x_{i}=y_{i},\ 1\le i\le k\}.
\]
 Thus $\operatorname{var}_{k}(u)\le Ce^{-\beta k}$.

Two locally Hölder continuous functions $f,g:\Sigma^{+}\to\mathbb{R}$
are \textit{cohomologous}, denoted by $f\sim_{c}g$, if
\[
S_{n}f(\underline{x})=S_{n}g(\underline{x})\qquad\text{for every }n\ge1\text{ and }\underline{x}\in\operatorname{Fix}^{n}.
\]

The notion of arithmeticity describes whether the periodic Birkhoff
sums of a potential lie in a common lattice. A potential $u$ is \textit{arithmetic}
if the additive subgroup of $\mathbb{R}$ generated by 
\[
\{S_{n}u(x):x\in\operatorname{Fix}^{n},\ n\ge1\}
\]
 is cyclic. For a pair of potentials $f,g$, we call them \textit{independent}
if $af+bg$ is arithmetic only when $a=b=0$.

\subsection{Entropy gaps and pressure}

For a locally Hölder potential $u$, set 
\[
S(u,a)=\sup_{x\in[a]}u(x),\qquad Z_{1}(u,s)=\sum_{a\in\mathcal{A}}e^{-sS(u,a)}.
\]
 Following \cite{BCKMcounting}, we say that $u$ has a \textit{strong
entropy gap at infinity} if $Z_{1}(u,s)$ has a finite critical exponent
$d(u)>0$ and diverges at $s=d(u)$.

Let $\mathcal{M}_{\sigma}$ denote the space of $\sigma$-invariant
Borel probability measures on $\Sigma^{+}$. The \textit{pressure}
of a real-valued locally Hölder potential $u$ is 
\[
P(u)=\sup\left\{ h_{\sigma}(\mu)+\int u\,d\mu:\mu\in\mathcal{M}_{\sigma},\ -\int u\,d\mu<\infty\right\} .
\]
 A measure attaining this supremum is called an \textit{equilibrium
state} for $u$.

Let $u:\Sigma^{+}\to\mathbb{R}$ be a potential with finite pressure.
A Borel probability measure $\nu$ on $\Sigma^{+}$ is a \textit{Gibbs
state} for $u$ if there exists $Q\ge1$ such that
\[
Q^{-1}\le\frac{\nu(p)}{\exp(S_{n}u(x)-nP(u))}\le Q
\]
for every $n$-cylinder $p$ and every $x\in p$. This estimate is
called the \textit{Gibbs property}.

The following result relates Gibbs states to equilibrium states.
\begin{thm}[{Mauldin and Urbański \cite[Theorem 2.2.9]{Mauldin:2003dn}; Sarig
\cite[Theorem 4.9]{Sarig:2009wta}}]
\label{thm:gibbs-equilibrium}Let $(\Sigma^{+},\sigma)$ be a topologically
mixing countable-state Markov shift with BIP. A real-valued, locally
Hölder continuous potential $u$ with finite pressure has a unique
$\sigma$-invariant Gibbs state $\mu_{u}$. If $-\int u\,d\mu_{u}<\infty$,
then $\mu_{u}$ is also the unique equilibrium state for $u$.
\end{thm}

\subsection{Transfer operators and pressure derivatives}\label{sec:transfer-operators}

We first introduce a parameter domain $D$ on which the potentials
$\langle\mathbf{z},\mathbf{f}\rangle$ have finite pressure and their
transfer operators admit local analytic perturbations. Our domain
is a slight modification of the domain $D$ in \cite[(2.1)]{KMcorrleation},
as explained in the remark below.

For the fixed positive roof representatives $\mathbf{f}=(f,g)$, define
\begin{equation}
D=D(\mathbf{f}):=\left\{ \mathbf{z}=(z_{1},z_{2})\in\mathbb{R}^{2}:\ z_{1}+z_{2}<-d(f),\quad\inf_{x\in\Sigma^{+}}\bigl(-\langle\mathbf{z},\mathbf{f}(x)\rangle\bigr)>0\right\} .\label{eq:D}
\end{equation}
For $\mathbf{z}\in D$, the potential $-\langle\mathbf{z},\mathbf{f}\rangle$
is bounded below on $\Sigma^{+}$ by a positive constant depending
only on $\mathbf{z}$. Since $g-f$ is bounded, $-\langle\mathbf{z},\mathbf{f}\rangle$
differs by a bounded function from $-(z_{1}+z_{2})f$. Thus, as in
the proof of \cite[Theorem C*]{BCKMcounting}, it has a strong entropy
gap at infinity and 
\[
d(-\langle\mathbf{z},\mathbf{f}\rangle)=\frac{d(f)}{-(z_{1}+z_{2})}<1.
\]
In particular, $\mathbb{P}(\mathbf{z}):=P(\langle\mathbf{z},\mathbf{f}\rangle)<\infty$. 
\begin{rem}
\label{rem:domainD}We use a slightly larger domain than the one in
\cite[(2.1)]{KMcorrleation}. The summability condition is the same,
and we impose uniform positivity directly. This formulation retains
the thermodynamic properties needed below.
\begin{enumerate}
\item To see that $D$ is open, fix $\mathbf{z}\in D$ and take $\kappa>0$
such that $-\langle\mathbf{z},\mathbf{f}\rangle\ge\kappa$. A convex
combination of this bound and $-\langle\mathbf{z},\mathbf{f}\rangle\ge-(z_{1}+z_{2})f-|z_{2}|\|g-f\|_{\infty}$,
with sufficiently small positive weight on the second bound, gives
$-\langle\mathbf{z},\mathbf{f}\rangle\ge\kappa/2+\delta f$ for some
$\delta>0$. Since $\langle\Delta\mathbf{z},\mathbf{f}\rangle=(\Delta z_{1}+\Delta z_{2})f+\Delta z_{2}(g-f)$,
sufficiently small perturbations preserve the positive lower bound
and the strict inequality $z_{1}+z_{2}<-d(f)$.
\item Let $h_{g}$ denote the entropy of $g$, defined analogously to $h_{f}$.
By \cite[Corollary 1.2]{BCKMcounting}, $h_{f},h_{g}>d(f)=d(g)$.
Since $f$ and $g$ are bounded away from zero, $-D$ contains both
intercepts $(h_{f},0)$ and $(0,h_{g})$, and the zero-pressure curve
extends past them.
\item The proof of \cite[Proposition 2.5]{KMcorrleation} applies on $D$:
the potential $\langle\mathbf{z},\mathbf{f}\rangle$ has a unique
equilibrium state $\mu_{\mathbf{z}}$, and $f,g\in L^{n}(\mu_{\mathbf{z}})$
for all $n\ge1$.
\item Near each $\mathbf{z}\in D$, the real parts of the complexified potentials
are bounded above by $-(d(f)+\epsilon)f+C$ for some $\epsilon>0$
and $C>0$. For $\mathbf{w}$ in this complex neighborhood of $\mathbf{z}$,
set $s=d(f)+\epsilon$. The preceding bound gives 
\[
\sum_{a\in\mathcal{A}}\sup_{x\in[a]}\left|e^{\langle\mathbf{w},\mathbf{f}(x)\rangle}\right|\le e^{C}\sum_{a\in\mathcal{A}}e^{-s\inf_{[a]}f}\le e^{C+s\operatorname{var}_{1}(f)}Z_{1}(f,s)<\infty.
\]
 The second inequality uses $\sup_{[a]}f-\inf_{[a]}f\le\operatorname{var}_{1}(f)$,
and the series converges because $s>d(f)$. Each point has at most
one preimage in each one-cylinder, so the sum on the left bounds the
norm of $\mathcal{L}_{\langle\mathbf{w},\mathbf{f}\rangle}$ on bounded
functions with the supremum norm. This is the summability used in
the proof of \cite[Theorem 2.7]{KMcorrleation}. The transfer operators
and their leading spectral data therefore admit the local analytic
perturbations described in \cite[Corollaries 2.9--2.10]{KMcorrleation}.
\end{enumerate}
\end{rem}

We now introduce the transfer operators associated with the potentials
on $D$ and recall how their spectral data describe the derivatives
of $\mathbb{P}$. The \textit{transfer operator} of a potential $u$
is defined by 
\[
\mathcal{L}_{u}\varphi(x)=\sum_{\sigma y=x}e^{u(y)}\varphi(y).
\]
 By \cite[Theorem 2.6]{KMcorrleation}, for each $\mathbf{z}\in D$,
there are a positive locally Hölder function $\mathsf{h}_{\mathbf{z}}$
and a probability measure $\nu_{\mathbf{z}}$ satisfying 
\[
\mathcal{L}_{\langle\mathbf{z},\mathbf{f}\rangle}\mathsf{h}_{\mathbf{z}}=e^{\mathbb{P}(\mathbf{z})}\mathsf{h}_{\mathbf{z}},\qquad\mathcal{L}^{*}_{\langle\mathbf{z},\mathbf{f}\rangle}\nu_{\mathbf{z}}=e^{\mathbb{P}(\mathbf{z})}\nu_{\mathbf{z}}.
\]
 We normalize $\mathsf{h}_{\mathbf{z}}$ by $\nu_{\mathbf{z}}(\mathsf{h}_{\mathbf{z}})=1$.
Then $\mu_{\mathbf{z}}=\mathsf{h}_{\mathbf{z}}\nu_{\mathbf{z}}$,
and $\mathsf{h}_{\mathbf{z}}$ is bounded above and bounded away from
zero.

The first derivatives of $\mathbb{P}$ are given by averages with
respect to $\mu_{\mathbf{z}}$, while the second derivatives are expressed
in terms of asymptotic variances and covariances. We recall the definitions
of asymptotic variance and covariance from \cite[Section 2.3]{KMcorrleation}
before stating the pressure derivative formulas.

For $\mu\in\mathcal{M}_{\sigma}$ and $u\in L^{2}(\mu)$, the \textit{(asymptotic)
variance} is 
\[
\operatorname{Var}(u,\mu)=\lim_{n\to\infty}\frac{1}{n}\int\left(S_{n}u-n\int u\,d\mu\right)^{2}d\mu,
\]
 whenever the limit exists. Similarly, the \textit{asymptotic covariance}
is 
\[
\operatorname{Cov}(u,v,\mu)=\lim_{n\to\infty}\frac{1}{n}\int\left(S_{n}u-n\int u\,d\mu\right)\left(S_{n}v-n\int v\,d\mu\right)d\mu
\]
 whenever this limit exists.

By \cite[Corollary 2.10]{KMcorrleation}, $\mathbb{P}$ is real analytic
on $D$, with 
\[
\nabla\mathbb{P}(\mathbf{z})=\begin{pmatrix}\int f\,d\mu_{\mathbf{z}}\\
\int g\,d\mu_{\mathbf{z}}
\end{pmatrix},\qquad\nabla^{2}\mathbb{P}(\mathbf{z})=\begin{pmatrix}\operatorname{Var}(f,\mu_{\mathbf{z}}) & \operatorname{Cov}(f,g,\mu_{\mathbf{z}})\\
\operatorname{Cov}(f,g,\mu_{\mathbf{z}}) & \operatorname{Var}(g,\mu_{\mathbf{z}})
\end{pmatrix}.
\]
 Expanding the variance of a linear combination gives 
\[
\operatorname{Var}(\langle\mathbf{v},\mathbf{f}\rangle,\mu_{\mathbf{z}})=\mathbf{v}^{\top}\nabla^{2}\mathbb{P}(\mathbf{z})\mathbf{v}<\infty\qquad(\mathbf{v}\in\mathbb{R}^{2}).
\]
 Since $f$ and $g$ are independent, the Hessian is positive definite.

\subsection{The Manhattan curve and admissible slopes}\label{sec:manhattan-admissible-slopes}

As in the introduction, we define the \textit{Manhattan curve} by
\[
\mathcal{C}(\mathbf{f})=\{(a,b)\in-D:P(-af-bg)=0\}.
\]
 We follow the construction in \cite{KMcorrleation}, with the domain
$D$ defined by eq. (\ref{eq:D}) in the above subsection. As noted
in Remark \ref{rem:domainD}, $\mathcal{C}(\mathbf{f})$ contains
the intercepts $(h_{f},0)$ and $(0,h_{g})$ and extends locally into
$b<0$ near $(h_{f},0)$ and into $a<0$ near $(0,h_{g})$.

The pressure derivative formulas and the positive definiteness of
the Hessian give real analyticity and strict convexity of $\mathcal{C}(\mathbf{f})$,
as in \cite[Theorem C*]{BCKMcounting} and \cite[Theorem 2.14]{KMcorrleation}.
At a point $(a,b)$ on the curve, the normal has slope 
\[
\frac{\int g\,d\mu_{-af-bg}}{\int f\,d\mu_{-af-bg}}
\]
where $\mu_{-af-bg}$ is the equilibrium state for $-af-bg$. In particular,
at $(h_{f},0)$ this slope is the pressure intersection $I(f,g)$
defined in the introduction. We write $\mathcal{S}(\mathbf{f})$ for
the open interval of these normal slopes, called the \textit{admissible
slopes}.

By strict convexity, each $m\in\mathcal{S}(\mathbf{f})$ determines
a unique point $(a_{m},b_{m})\in\mathcal{C}(\mathbf{f})$ at which
the normal has slope $m$. Following \cite[Notation 2.15]{KMcorrleation},
set 
\[
\begin{gathered}\mathbf{z}_{m}=(-a_{m},-b_{m}),\qquad\mu_{m}=\mu_{\mathbf{z}_{m}},\qquad t_{m}=\left(\int f\,d\mu_{m}\right)^{-1},\\
\mathbf{m}=(1,m)^{\top},\qquad\mathbf{x}_{m}=\mathbf{m}/t_{m}=\nabla\mathbb{P}(\mathbf{z}_{m}).
\end{gathered}
\]
 These parameters depend real analytically on $m$; see \cite[Corollary 2.16]{KMcorrleation}.

The point $(a_{m},b_{m})$ also determines the \textit{correlation
number} of ${\bf f}$ at slope $m$:
\[
H_{\mathbf{f}}(m)=a_{m}+mb_{m}.
\]
 For the slopes covered by \cite[Theorems 1.1 and 1.3]{KMcorrleation},
this number gives the exponential growth rate of the joint counts.
Of particular interest is the slope at the intercept $(h_{f},0)$.
By the formula for the normal slope, it is the pressure intersection
\[
m_{0}=I(f,g)=\frac{\int g\,d\mu_{-h_{f}f}}{\int f\,d\mu_{-h_{f}f}}.
\]
Thus $m_{0}\in\mathcal{S}(\mathbf{f})$, $(a_{m_{0}},b_{m_{0}})=(h_{f},0)$,
and $H_{\mathbf{f}}(m_{0})=h_{f}$.

To estimate the counts uniformly in $m$, we return to the transfer
operator at ${\bf z}_{m}$. We write $\mathsf{h}_{m}=\mathsf{h}_{\mathbf{z}_{m}}$
and $\nu_{m}=\nu_{\mathbf{z}_{m}}$. Since $\mathbb{P}(\mathbf{z}_{m})=0$,
the (normalized) Ruelle--Perron--Frobenius (RPF) data at ${\bf z}_{m}$
satisfy the following identities: 
\[
\mathcal{L}_{\langle\mathbf{z}_{m},\mathbf{f}\rangle}\mathsf{h}_{m}=\mathsf{h}_{m},\qquad\mathcal{L}^{*}_{\langle\mathbf{z}_{m},\mathbf{f}\rangle}\nu_{m}=\nu_{m},\qquad\mu_{m}=\mathsf{h}_{m}\nu_{m},\qquad\nu_{m}(1)=\nu_{m}(\mathsf{h}_{m})=1.
\]

We first show that the Gibbs constant can be chosen uniformly for
$m$ in any compact interval $J\subset\mathcal{S}(\mathbf{f})$.
\begin{prop}
\label{prop:H_m}\label{prop:compact-Gibbs} Let $J\subset\mathcal{S}(\mathbf{f})$
be a compact interval. There are $Q_{J},C_{J}>0$, $h_{J}>0$ and
$0<\vartheta<1$ such that, for every $m\in J$, $n$-cylinder $p$,
and $\underline{x}\in p$, 
\[
Q^{-1}_{J}e^{-a_{m}S_{n}f(\underline{x})-b_{m}S_{n}g(\underline{x})}\le\mu_{m}(p)\le Q_{J}e^{-a_{m}S_{n}f(\underline{x})-b_{m}S_{n}g(\underline{x})},\qquad h_{J}\le\mathsf{h}_{m}\le C_{J},\qquad\operatorname{var}_{k}(\mathsf{h}_{m})\le C_{J}\vartheta^{k}.
\]
\end{prop}

\begin{proof}
By \cite[Theorem 2.6 and Corollary 2.9]{KMcorrleation}, the map $\mathbf{z}\mapsto\mathsf{h}_{\mathbf{z}}$
is locally analytic in the Banach space of bounded locally $\beta$-Hölder continuous functions, for a fixed $\beta>0$. Each $\mathsf{h}_{\mathbf{z}}$
is bounded away from zero. Since $\{\mathbf{z}_{m}:m\in J\}$ is a
compact subset of $D$, there exist $h_{J},C_{J}>0$ and $0<\vartheta<1$
such that
\[
h_{J}\le\mathsf{h}_{m}\le C_{J},\qquad\operatorname{var}_{k}(\mathsf{h}_{m})\le C_{J}\vartheta^{k}
\]
for every $m\in J$ and $k\ge1$.

Set $u_{m}=\langle\mathbf{z}_{m},\mathbf{f}\rangle=-a_{m}f-b_{m}g$.
The local Hölder constants of $u_{m}$ are uniformly bounded for $m\in J$.
Thus there is $A_{J}>0$ such that
\[
|S_{n}u_{m}(\ul x)-S_{n}u_{m}(\ul y)|\le\sum^{n}_{k=1}\operatorname{var}_{k}(u_{m})\le A_{J}
\]
for every $m\in J$, $n\ge1$, $p\in\Lambda_{n}$, and $\ul x,\ul y\in p$.
Following the proof of \cite[Theorem 4.9]{Sarig:2009wta}, we use
$\mathcal{L}^{*}_{u_{m}}\nu_{m}=\nu_{m}$ and $\mu_{m}=\mathsf{h}_{m}\nu_{m}$
to obtain
\[
h_{J}e^{-A_{J}}e^{S_{n}u_{m}(\ul x)}\nu_{m}(\sigma^{n}p)\le\mu_{m}(p)\le C_{J}e^{A_{J}}e^{S_{n}u_{m}(\ul x)}\nu_{m}(\sigma^{n}p)\qquad(\ul x\in p).
\]

Since $\nu_{m}$ is a probability measure, $\nu_{m}(\sigma^{n}p)\le1$.
For the lower bound, BIP gives a finite set $\mathcal{B}\subset\mathcal{A}$
such that, for every $p\in\Lambda_{n}$, there is some $b\in\mathcal{B}$
with $[b]\subseteq\sigma^{n}p$. The Gibbs property of $\mu_{m}$
gives $\mu_{m}([b])>0$, and hence $\nu_{m}([b])>0$. Since $m\mapsto\nu_{m}([b])$
is continuous, $J$ is compact, and $\mathcal{B}$ is finite, we have
\[
c_{J}:=\min_{b\in\mathcal{B}}\min_{m\in J}\nu_{m}([b])>0.
\]
It follows that $c_{J}\le\nu_{m}(\sigma^{n}p)\le1$. Substituting
these bounds into the preceding estimate gives a Gibbs constant $Q_{J}$
independent of $m$, $n$, and $p$.
\end{proof}

We conclude this subsection with formulas for the first and second
derivatives of $H_{\mathbf{f}}$ with respect to $m$.
\begin{lem}
\label{lem:H_m'=00003D000026H_m''} For $m\in\mathcal{S}(\mathbf{f})$,
\[
H_{\mathbf{f}}'(m)=b_{m},\qquad H_{\mathbf{f}}''(m)=-\frac{1}{V_{m}},\qquad V_{m}=\frac{\operatorname{Var}(g-mf,\mu_{m})}{\int f\,d\mu_{m}}>0.
\]
In particular, $H_{\mathbf{f}}$ is strictly concave and
\[
H_{\mathbf{f}}(m)\le h_f
\qquad\text{for every }m\in\mathcal{S}(\mathbf{f}),
\]
with equality if and only if $m=I(f,g)$.
\end{lem}

\begin{proof}
Differentiating $\mathbb{P}(-a_{m},-b_{m})=0$ using the gradient
formula \cite[Corollary 2.10(2)]{KMcorrleation} and $\int g\,d\mu_{m}=m\int f\,d\mu_{m}$,
we obtain $a_{m}'+mb_{m}'=0$. Consequently, 
\[
H_{\mathbf{f}}'(m)=b_{m},\qquad H_{\mathbf{f}}''(m)=b_{m}'.
\]
The chain rule gives 
\[
\frac{d}{dm}\begin{pmatrix}\int f\,d\mu_{m}\\
\int g\,d\mu_{m}
\end{pmatrix}=\nabla^{2}\mathbb{P}(\mathbf{z}_{m})\begin{pmatrix}-a_{m}'\\
-b_{m}'
\end{pmatrix}=-b_{m}'\nabla^{2}\mathbb{P}(\mathbf{z}_{m})\begin{pmatrix}-m\\
1
\end{pmatrix}.
\]
On the other hand, differentiating $\int g\,d\mu_{m}=m\int f\,d\mu_{m}$
yields 
\[
(-m,1)\frac{d}{dm}\begin{pmatrix}\int f\,d\mu_{m}\\
\int g\,d\mu_{m}
\end{pmatrix}=\int f\,d\mu_{m}.
\]
Combining these identities with the Hessian formula in \cite[Corollary 2.10(3)]{KMcorrleation},
we obtain
\[
\int f\,d\mu_{m}=-b_{m}'(-m,1)\nabla^{2}\mathbb{P}(\mathbf{z}_{m})\begin{pmatrix}-m\\
1
\end{pmatrix}=-b_{m}'\operatorname{Var}(g-mf,\mu_{m}).
\]
The variance is positive by \cite[Corollary 2.10(4)]{KMcorrleation},
so $H_{\mathbf{f}}''(m)=b_{m}'=-1/V_{m}<0$.
At $m_0=I(f,g)$, we have $(a_{m_0},b_{m_0})=(h_f,0)$.
By the first two assertions, $H_{\mathbf f}$ is strictly concave
and $H_{\mathbf f}'(m_0)=b_{m_0}=0$. Thus $H_{\mathbf f}$ attains
its unique maximum at $m_0$, and
\[
h_f-H_{\mathbf f}(m)
=H_{\mathbf f}(m_0)-H_{\mathbf f}(m)\ge 0,
\]
with equality if and only if $m=m_0$.
\end{proof}

\section{Background in Geometry }\label{sec:Background-in-Geometry}

\subsection{Cusped Hitchin representations}

We briefly recall the background on cusped Hitchin representations
needed below, following the conventions of \cite{KMcorrleation,BCKMcounting,BCKMpressure}.
Let $\Gamma<\mathrm{PSL}(2,\mathbb{R})$ be a torsion-free non-elementary,
geometrically finite Fuchsian group which is not convex cocompact,
and let $\Lambda(\Gamma)\subset\partial\mathbb{H}^{2}$ denote its
\textit{limit set}, the set of accumulation points of $\Gamma\cdot o$
in $\partial\mathbb{H}^{2}$ for any $o\in\mathbb{H}^{2}$.

Following \cite[Section 7.1]{KMcorrleation}, we recall positivity
for complete flags. A \textit{complete flag} $F=(F^{0},\ldots,F^{d})$
in $\mathbb{R}^{d}$ is a nested sequence of subspaces with $\dim F^{i}=i$.
We denote the space of complete flags by $\mathcal{F}_{d}$. Two flags
$F,G$ are \textit{transverse} if $F^{i}\cap G^{d-i}=\{0\}$ for every
$0\le i\le d$.

Given an ordered basis $\mathbf{b}=(b_{1},\ldots,b_{d})$, let $U_{>0}(\mathbf{b})$
denote the set of linear maps whose matrices in this basis are upper
triangular and unipotent, with every minor not forced to vanish by
upper triangularity positive. A pair of flags is \textit{positive}
if it is transverse. For $k\ge3$, an ordered tuple $(F_{1},\ldots,F_{k})$
is \textit{positive} if $F_{1}$ and $F_{k}$ are transverse and there
exist an ordered basis $\mathbf{b}$ with $b_{i}\in F^{i}_{1}\cap F^{d-i+1}_{k}$
for every $1\le i\le d$, and $u_{2},\ldots,u_{k-1}\in U_{>0}(\mathbf{b})$
such that
\[
F_{i}=u_{k-1}\cdots u_{i}F_{k},\qquad2\le i\le k-1.
\]

A map $\xi:\Lambda(\Gamma)\to\mathcal{F}_{d}$ is \textit{positive}
if it sends every cyclically ordered tuple of at least two distinct
points in $\Lambda(\Gamma)$, in either orientation, to a positive
tuple of flags.
\begin{defn}
Following Canary, Zhang, and Zimmer \cite{CZZcusped}, a representation
$\rho:\Gamma\to\mathrm{PSL}(d,\mathbb{R})$ is \textit{cusped Hitchin}
if it admits a continuous, $\rho$-equivariant positive map $\xi_{\rho}:\Lambda(\Gamma)\to\mathcal{F}_{d}$.
Here equivariance means that $\xi_{\rho}(\gamma x)=\rho(\gamma)\xi_{\rho}(x)$
for all $\gamma\in\Gamma$ and $x\in\Lambda(\Gamma)$.
\end{defn}

To associate length functions to $\rho$, let
\[
\mathfrak{a}=\left\{ x\in\mathbb{R}^{d}:\sum^{d}_{i=1}x_{i}=0\right\} ,\qquad\mathfrak{a}^{+}=\{x\in\mathfrak{a}:x_{1}\ge\cdots\ge x_{d}\}.
\]
Here $\mathfrak{a}$ is the Cartan subspace and $\mathfrak{a}^{+}$
is the closed positive Weyl chamber. The \textit{Jordan projection}
$\lambda:\mathrm{PSL}(d,\mathbb{R})\to\mathfrak{a}^{+}$ records the
logarithms of the eigenvalue moduli of an $\mathrm{SL}(d,\mathbb{R})$
representative, in decreasing order and with multiplicity. The simple
roots are $\alpha_{i}(x)=x_{i}-x_{i+1}$ for $1\le i\le d-1$. For
a nonzero linear combination $\phi=\sum^{d-1}_{i=1}c_{i}\alpha_{i}$
with $c_{i}\ge0$, the \textit{$\phi$-length} is
\[
\ell^{\phi}_{\rho}(\gamma)=\phi\bigl(\lambda(\rho(\gamma))\bigr).
\]
It depends only on the conjugacy class of $\gamma$ and is positive
for hyperbolic $\gamma$ \cite[Section 7.2]{KMcorrleation}.
\begin{example}[A once-punctured torus in $\mathrm{PSL}(3,\mathbb{R})$]
Let $\Gamma<\mathrm{PSL}(2,\mathbb{R})$ be generated by the images
of
\[
A=\begin{pmatrix}2 & 1\\
1 & 1
\end{pmatrix},\qquad B=\begin{pmatrix}2 & -1\\
-1 & 1
\end{pmatrix}.
\]
These matrices pair opposite sides of the ideal quadrilateral with
vertices $-1,0,1,\infty$, giving a complete once-punctured torus.
The commutator $[A,B]$ acts by $z\mapsto z+6$ and represents the
cusp.

Let $\iota_{3}:\mathrm{PSL}(2,\mathbb{R})\to\mathrm{PSL}(3,\mathbb{R})$
be the irreducible representation induced by the symmetric square
of the standard representation of $\mathrm{SL}(2,\mathbb{R})$. In
the coordinates given by $(x,y)\mapsto(x^{2},xy,y^{2})$, the images
of the generators are represented by
\[
\iota_{3}(A)=\begin{pmatrix}4 & 4 & 1\\
2 & 3 & 1\\
1 & 2 & 1
\end{pmatrix},\qquad\iota_{3}(B)=\begin{pmatrix}4 & -4 & 1\\
-2 & 3 & -1\\
1 & -2 & 1
\end{pmatrix}.
\]
The restriction $\rho=\iota_{3}|_{\Gamma}$ is cusped Hitchin \cite[Introduction]{BCKMpressure}.
Taking $\phi_{\mathrm{H}}=\alpha_{1}+\alpha_{2}$ gives $\phi_{\mathrm{H}}(x)=x_{1}-x_{3}$,
so
\[
\ell^{\phi_{\mathrm{H}}}_{\rho}(\gamma)=\log\frac{r_{1}(\gamma)}{r_{3}(\gamma)},
\]
where $r_{1}(\gamma)$ and $r_{3}(\gamma)$ are the largest and smallest
eigenvalue moduli of $\rho(\gamma)$. This is the \textit{Hilbert
translation length} in the normalization of \cite{BCKMpressure}.
Let $\gamma_{h}\in\Gamma$ be a hyperbolic element with translation
length $L(\gamma_{h})$. The eigenvalue moduli of $\rho(\gamma_{h})$
are $e^{L(\gamma_{h})},1,e^{-L(\gamma_{h})}$, so $\ell^{\phi_{\mathrm{H}}}_{\rho}(\gamma_{h})=2L(\gamma_{h})$.
\end{example}

In the next subsection, we recall the symbolic coding of the geodesic
flow and the roof functions that encode the $\phi$-lengths of cusped
Hitchin representations.

\subsection{Coding and the roof function}\label{subsec:Coding}

As in \cite{BCKMcounting,BCKMpressure,KMcorrleation}, we use the
countable coding of Dal’bo--Peigné \cite{Dalbo:1996wh} in the infinite-area
case and that of Ledrappier--Sarig \cite{Ledrappier:2008wq}, building
on Stadlbauer \cite{Stadlbauer:2004va}, in the finite-area case.
These codings were used in \cite{BCKMcounting} to construct length-describing
roof functions for cusped Hitchin representations.

Since $\Gamma$ is geometrically finite, its \textit{conical limit
set} $\Lambda_{c}(\Gamma)$ is the complement in $\Lambda(\Gamma)$
of the fixed points of parabolic elements of $\Gamma$. The symbolic
models above provide a coding of $\Lambda_{c}(\Gamma)$ through the
map $\omega$ in the following theorem.
\begin{thm}[\cite{BCKMcounting}, Theorem 9.3; \cite{Ledrappier:2008wq}]
\label{thm:coding} Let $\Gamma<\sf{PSL}(2,\bb R)$ be a torsion-free
geometrically finite (not convex cocompact) Fuchsian group. Then there
exists a topologically mixing countable state Markov shift $(\Sigma^{+},\sigma)$
with the BIP property that codes the recurrent portion of the geodesic
flow on $T^{1}(\mathbb{H}^{2}/\Gamma)$. Let $\mathcal{A}$ be the
alphabet of $\Sigma^{+}$, there exist maps 
\[
G:\mathcal{A}\to\Gamma,\omega:\Sigma^{+}\to\Lambda(\Gamma),\qquad\text{and}\quad r:\mathcal{A}\to\mathbb{N}
\]
with the following properties:
\begin{enumerate}
\item $\omega$ is locally Hölder continuous and finite-to-one, and $\omega(\Sigma^{+})=\Lambda_{c}(\Gamma)$,
where $\Lambda_{c}(\Gamma)$ is the conical limit set. Moreover, $\omega(\ul x)=G(x_{1})\omega(\sigma(\ul x))$
for all $x\in\Sigma^{+}$.
\item If $\ul x\in\mathrm{Fix}^{n}$, then $\omega(\ul x)$ is the attracting
fixed point of $G(x_{1})\cdots G(x_{n})$. Moreover, if $\gamma\in\Gamma$
is hyperbolic, then there exists $\ul x\in\mathrm{Fix}^{n}$ (for
some $n$) so that $\gamma$ is conjugate to $G(x_{1})\cdots G(x_{n})$
and $\ul x$ is unique up to the shift.
\item The alphabet can be decomposed as $\mathcal{A}=\mathcal{A}_{1}\sqcup\mathcal{A}_{2}$
where $\mathcal{A}_{1}$ is finite. We call the elements of $\mathcal{A}_{1}$
\textbf{type 1} letters and the elements in $\mathcal{A}_{2}$\textbf{
type 2} letters.

For $q\in\mathcal{A}_{1}$, we have $r(q)=1$.

A type 2 letter is associated to a parabolic excursion. More precisely,
there is a finite collection $\mathcal{P}$ of parabolic elements
of $\Gamma$, a finite collection $\mathcal{R}\subset\Gamma$ such
that for any $q\in\mathcal{A}_{2}$, its image can be written in the
form

\[
G(q)=w^{r(q)-2}g_{q},\ w\in\mathcal{P},\ g_{q}\in\mathcal{R}.
\]
In particular, there are only finitely many possible cusp and remainder
data.
\end{enumerate}
\end{thm}

We now discuss in more detail the type-1 and type-2 letters appearing
in the theorem above.

Let $\mathscr{S}$ be the finite alphabet labeling the oriented sides
of the fundamental polygon in the original Bowen--Series coding.
We identify each symbol with its associated side-pairing element of
$\Gamma$. We use the descriptions in \cite[Section 9.4]{BCKMcounting},
with $\ell$ denoting the parabolic repetition number.

Finite-area case (Ledrappier--Sarig). Let $\mathscr{W}$ be the finite
collection of long vertex cycles: these are repetitions, to a sufficiently
large common length $N_{*}$, of the side-pairing words around ideal
vertices of the polygon. Type-1 letters form a finite set $\mathcal{A}_{1}$.
Type-2 letters have the form 
\[
q^{\ell}_{\mathfrak{s}}=(s_{\mathrm{in}},w^{\ell},w_{1},\ldots,w_{k-1},s_{\mathrm{out}}),\qquad\mathfrak{s}=(s_{\mathrm{in}},w,k,s_{\mathrm{out}}),
\]
where $s_{\mathrm{in}},s_{\mathrm{out}}\in\mathscr{S}$, $w=(w_{1},\ldots,w_{N_{*}})\in\mathscr{W}$,
$\ell\ge1$, and $1\le k\le N_{*}$. We call $\mathfrak{s}$ the \textit{shape}
of the letter; only $\ell$ varies within a shape. With the normalization
of Bray, Canary, Kao, and Martone, 
\[
G(q^{\ell}_{\mathfrak{s}})=w^{\ell-1}w_{1}\cdots w_{k-1},\qquad r(q^{\ell}_{\mathfrak{s}})=\ell+1.
\]
The product $w_{1}\cdots w_{k-1}$ is empty when $k=1$.
\begin{rem}
Our symbols $s_{\mathrm{in}},s_{\mathrm{out}}$ correspond to $a,c$
in \cite[Lemma 2.1]{Ledrappier:2008wq} and to $b,c$ in \cite[Section 9.4]{BCKMcounting}.
We use this notation to avoid confusion with $a$, which denotes a
general letter of $\mathcal{A}$ below.
\end{rem}

Infinite-area case (Dal’bo--Peigné). Let $\mathscr{P}\subset\mathscr{S}$
be the parabolic generators, including both orientations. We take
\[
\mathcal{A}_{1}=\mathscr{S}\setminus\mathscr{P},\qquad\mathcal{A}_{2}=\{p^{\ell}:p\in\mathscr{P},\ \ell\ge1\}.
\]
Thus a parabolic generator itself is included in $\mathcal{A}_{2}$.
For a fixed oriented generator $\mathfrak{s}=p$, set 
\[
q^{\ell}_{\mathfrak{s}}=p^{\ell},\qquad G(q^{\ell}_{\mathfrak{s}})=p^{\ell},\qquad r(q^{\ell}_{\mathfrak{s}})=\ell+1.
\]
Transitions exclude inverse cancellation and consecutive blocks from
the same peripheral cyclic subgroup. These restrictions are independent
of $\ell$, including $\ell=1$.

In either case, the set $\mathfrak{S}$ of shapes is finite, and 
\[
\mathcal{A}_{2}=\bigsqcup_{\mathfrak{s}\in\mathfrak{S}}\mathcal{A}_{2,\mathfrak{s}},\qquad\mathcal{A}_{2,\mathfrak{s}}=\{q^{\ell}_{\mathfrak{s}}:\ell\ge1\}.
\]
Write $\mathfrak{s}(q)=\mathfrak{s}$ for $q\in\mathcal{A}_{2,\mathfrak{s}}$.
When the shape is fixed, we abbreviate $q^{\ell}_{\mathfrak{s}}$
to $q^{\ell}$ and put $q=q^{1}$. Here $\ell$ is the repetition
number in the displayed words; $q^{\ell}$ need not be a group power
of $q$. The function $r$ is the auxiliary function of \cite[Section 9.4]{BCKMcounting},
not the number of original symbols in a partition word.
\begin{prop}[Type-2 shapes]
\label{prop:shapes}For each type-2 shape $\mathfrak{s}\in\mathfrak{S}$,
the family of type-2 letters $(q^{\ell}_{\mathfrak{s}})_{\ell\ge1}$
has the following properties:
\begin{enumerate}
\item If $aq^{\ell}_{\mathfrak{s}}$ is admissible for some $a\in\mathcal{A}$
and $\ell\ge1$, then $aq^{\ell'}_{\mathfrak{s}}$ is admissible for
every $\ell'\ge1$.
\item If $q^{\ell}_{\mathfrak{s}}b$ is admissible for some $b\in\mathcal{A}$
and $\ell\ge1$, then $q^{\ell'}_{\mathfrak{s}}b$ is admissible for
every $\ell'\ge1$.
\item For every $\ell\ge1$, 
\[
r(q^{\ell}_{\mathfrak{s}})=\ell+1.
\]
\end{enumerate}
\end{prop}

\begin{proof}
In the finite-area case, fix a shape $\mathfrak{s}=(s_{\mathrm{in}},w,k,s_{\mathrm{out}})$,
so that
\[
q^{\ell}_{\mathfrak{s}}=(s_{\mathrm{in}},w^{\ell},w_{1},\ldots,w_{k-1},s_{\mathrm{out}}).
\]
By the transition rules in \cite[Lemma 2.1 and its proof]{Ledrappier:2008wq},
the admissible predecessors are determined by the first $N_{*}$ symbols,
$(s_{\mathrm{in}},w_{1},\ldots,w_{N_{*}-1})$, and the admissible
successors by the last $N_{*}$ symbols,
\[
(w_{k+1},\ldots,w_{N_{*}},w_{1},\ldots,w_{k-1},s_{\mathrm{out}}).
\]
Both blocks are independent of $\ell$, proving (1) and (2).

In the infinite-area case, $q^{\ell}_{\mathfrak{s}}=p^{\ell}$ for
an oriented parabolic generator $p$. Its admissible predecessors
and successors are all type-1 letters and the type-2 letters $(p')^{j}$
with $p'\notin\{p,p^{-1}\}$ \cite[Section 9.4]{BCKMcounting}. These
sets do not depend on $\ell$, so (1) and (2) also hold in this case.
The identity in (3) follows from the formulas for $r$ in the two
codings.
\end{proof}

For the theorem below, $[q]$ denotes the one-cylinder beginning with
$q$.
\begin{thm}[{\cite[Theorem D*]{BCKMcounting}, specialized to cusped Hitchin representations}]
\label{thm:Hitchinpotentials} Let $\Gamma<\mathrm{PSL}(2,\mathbb{R})$
be a torsion-free non-elementary, geometrically finite Fuchsian group
which is not convex cocompact. Let $\rho:\Gamma\to\mathrm{PSL}(d,\mathbb{R})$
be a cusped Hitchin representation, and let $\phi$ be a nonzero positive
linear combination of the simple roots. Then there exists a locally
Hölder continuous roof function $\tau^{\phi}_{\rho}:\Sigma^{+}\to\mathbb{R}$
with the following properties:
\begin{enumerate}
\item If $\ul x=\overline{x_{1}\cdots x_{n}}$ is a periodic element of
$\Sigma^{+},$ then 
\[
S_{n}\tau^{\phi}_{\rho}(\ul x)=\ell^{\phi}_{\rho}(G(x_{1})\cdots G(x_{n}))=\phi\!\left(\lambda\!\left(\rho(G(x_{1})\cdots G(x_{n}))\right)\right).
\]
\item $\tau^{\phi}_{\rho}$ is eventually positive.
\item There are positive coefficients $c_{\mathfrak{s}}(\rho,\phi)$, one
for each shape in Proposition~\ref{prop:shapes}, and a constant
$C_{\rho,\phi}>0$, independent of the letter and excursion length,
such that: 
\begin{itemize}
\item if $a\in\mathcal{A}_{1}$, then for all $\ul x\in[a]$, 
\[
|\tau^{\phi}_{\rho}(\ul x)|\leq C_{\rho,\phi};
\]
\item \label{thm:Hitchinpotential-3}if $q^{\ell}\in\mathcal{A}_{2,\mathfrak{s}}$,
then for all $\ul x\in[q^{\ell}]$, 
\[
|\tau^{\phi}_{\rho}(\ul x)-c_{\mathfrak{s}}(\rho,\phi)\log(\ell+1)|\le C_{\rho,\phi}.
\]
\end{itemize}
\item \label{thm:Hitchinpotential-4} $\tau^{\phi}_{\rho}$ has a strong
entropy gap at infinity.
\item \label{thm:Hitchinpotential-5}If $\eta:\Gamma\to\mathrm{PSL}(d,\mathbb{R})$
is another cusped Hitchin representation, then there exists $C>0$
such that 
\[
|\tau^{\phi}_{\rho}(\ul x)-\tau^{\phi}_{\eta}(\ul x)|\leq C
\]
for all $x\in\Sigma^{+}.$
\item $\tau^{\phi}_{\rho}$ is non-arithmetic. 
\end{enumerate}
\end{thm}

The cusp estimate above is written in our repetition parameter: the
term $\log r(q^{\ell})$ in \cite[Theorem D*]{BCKMcounting} equals
$\log(\ell+1)$.
\begin{rem}
\label{rem:hitchinpotential}
\begin{enumerate}
\item The coding determines the type of each letter and the shape of each
type-2 letter. By items (\ref{thm:Hitchinpotential-3}) and (\ref{thm:Hitchinpotential-5})
of the preceding theorem, the product 
\[
\left(c_{\mathfrak{s}}(\rho,\phi)-c_{\mathfrak{s}}(\eta,\phi)\right)\log(\ell+1)
\]
remains bounded as $\ell\to\infty$. Hence $c_{\mathfrak{s}}(\rho,\phi)=c_{\mathfrak{s}}(\eta,\phi)$
for every type-2 shape $\mathfrak{s}$.
\item We state the roof theorem here only for cusped Hitchin representations.
The original result in \cite[Theorem D*]{BCKMcounting} applies to
a broader class of representations under additional hypotheses. To
apply the original theorem, we may lift the representations to $\mathrm{SL}(d,\mathbb{R})$,
since a torsion-free geometrically finite Fuchsian group that is not
convex cocompact is free. The length functions do not depend on the
lifts.
\item By \cite[Lemma 3.2(1)]{BCKMcounting}, the eventually positive roof
$\tau^{\phi}_{\rho}$ is cohomologous to a locally H\"older continuous
potential $f$ that is bounded away from zero and has the same strong
entropy gap at infinity. The bound $\|f-\tau^{\phi}_{\rho}\|_{\infty}<\infty$
and the analogous bound for $g$ ensure that the pointwise cusp estimates
hold for both representatives with the same leading coefficients.
The two potentials have identical ergodic sums on periodic orbits,
and cohomology preserves their pressure and equilibrium states whenever
defined. We therefore work with the positive representative $f$ in
what follows.
\item For $\rho,\eta$ and a fixed length functional $\phi$, fix the coding
above and a pair of locally Hölder roof representatives $\mathbf{f}=(f,g)$
with $f\sim_{c}\tau^{\phi}_{\rho}$, $g\sim_{c}\tau^{\phi}_{\eta}$
and $f,g>c>0$, with $\|f-\tau^{\phi}_{\rho}\|_{\infty}<\infty$ and
$\|g-\tau^{\phi}_{\eta}\|_{\infty}<\infty$. We write $\mathcal{C}^{\phi}(\rho,\eta)=\mathcal{C}(\mathbf{f})$
for the zero-pressure curve on $-D(\mathbf{f})$ and set $\mathcal{S}^{\phi}(\rho,\eta):=\mathcal{S}(\mathbf{f})$.
\end{enumerate}
\end{rem}

\section{Main Results}\label{sec:Main-Results}

\subsection{Set up for the proof}

Throughout this section, we use the geometric coding and roof functions
described in Section \ref{subsec:Coding}, taking the strictly positive
representatives $f,g\ge c>0$, following Remark \ref{rem:hitchinpotential}.
This choice preserves the periodic ergodic sums and the cusp estimates,
with possibly different bounded error terms. We use the parameter
conventions and RPF data of Section \ref{sec:Background-in-Thermodynamic},
together with the uniform bounds in Proposition~\ref{prop:compact-Gibbs}. 

Let $\Lambda_{k}$ denote the family of all admissible $k$-cylinders.
Fix a $k$-cylinder $p$ and a non-periodic endpoint $\underline{z}_{p}\in p$.
When the pair $\mathbf{f}$ is fixed, we suppress it in $M_{p}(t;\mathbf{f},m,R)$
and write $M_{p}(t;m,R)$.

For a cylinder $p$, we write 
\[
M_{p}(t;\mathbf{f},m,R)=\sum_{n\ge1}\frac{1}{n}\#\{x\in p\cap\operatorname{Fix}^{n}:S_{n}\mathbf{f}(x)\in t\mathbf{m}+R\}.
\]

Recall that for $m\in\mathcal{S}({\bf f})$ an admissible slope and
$R=(\alpha_{1},\beta_{1})\times(\alpha_{2},\beta_{2})$ a bounded
rectangle, and given a cylinder $p$ and a non-periodic sample point
$\underline{z}_{p}\in p$ we define 
\[
W(n,p,t;{\bf f},m,R):=\#\left\{ \ul y\in p\cap\sigma^{-n}(\underline{z}_{p}):\ S_{n}\mathbf{f}(\ul y)-(t,mt)\in R\right\} 
\]

We begin with a local counting estimate on a fixed cylinder. It strengthens
\cite[Theorem 6.1]{KMcorrleation} by making the convergence uniform
over compact intervals of admissible slopes.
\begin{thm}
\label{thm:loc-est} Let $J\subset\mathcal{S}({\bf f})$ be a compact
interval and let $p\in\Lambda_{k}$ and $R=(\alpha_{1},\beta_{1})\times(\alpha_{2},\beta_{2})$
be a bounded rectangle. Then, as $t\to\infty$ 
\[
\sup_{m\in J}\left|t^{3/2}e^{-tH_{\mathbf{f}}(m)}\sum_{n\geq1}\frac{1}{n}W(n,p,t;{\bf f},m,R)-C_{p}(m)K_{m}(R)\right|\to0
\]
where 
\[
K_{m}(R):=\frac{1}{\sqrt{2\pi V_{m}}}\int^{\beta_{1}}_{\alpha_{1}}e^{a_{m}v_{1}}\,dv_{1}\int^{\beta_{2}}_{\alpha_{2}}e^{b_{m}v_{2}}\,dv_{2}.
\]
Here $V_{m}=-1/H_{\mathbf{f}}''(m)$ and $C_{p}(m)=\mathsf{h}_{-a_{m}f-b_{m}g}(\underline{z}_{p})\nu_{-a_{m}f-b_{m}g}(p)$. 
\end{thm}

\begin{proof}
This result is a version of \cite[Theorem 6.1]{KMcorrleation} that
is uniform over compact intervals of admissible slopes. The proof
follows the same approach, with additional work to make the estimates
for negligible periods uniform and to treat nonzero constant phases
after summing over periods. We give the full proof in the appendix;
see Theorem~\ref{thm:A1} and Lemma \ref{lem:nonzero}.
\end{proof}

\begin{rem}
\label{rem:fixed-cylinder-asymptotic}\ 
\begin{enumerate}
\item  This is slightly different from the original statement in \cite[Theorem 6.1]{KMcorrleation},
where the counting window was $(t,t+\xi)\times(mt,mt+\xi)$. Nevertheless,
the present rectangular version follows immediately from the same
proof, with only the corresponding intervals of integration changed.
\item The coefficient in \cite[Theorem 6.1]{KMcorrleation} omits the factor
$\sqrt{\det\nabla^{2}\mathbb{P}^{*}(\mathbf{x}_{m})}$ when evaluating
the Gaussian sum leading to (6.3) on p.~1787, where $\mathbb{P}^{*}$
is the Legendre transform of $\mathbb{P}$. Including this factor
gives $(2\pi V_{m})^{-1/2}$, with $V_{m}$ defined in Lemma~\ref{lem:H_m'=00003D000026H_m''}.
See the proof of Lemma~\ref{lem:zero}. The same correction applies
to the coefficient $C(m,p,\xi)$ in the proof of \cite[Theorem 1.2]{KMcorrleation}.
\item This compact-uniform version is used both in the global counting theorem
and in its central-scaling consequences.
\end{enumerate}
\end{rem}

To pass from the fixed-cylinder estimate to Theorem \ref{thm:global-counting-M},
we need a bound that is summable over all one-cylinders and uniform
in $m\in J$. The following theorem provides this bound. 
\begin{thm}
\label{thm:W-summability} Let $J\subset\mathcal{S}({\bf f})$ be
a compact interval and let $R$ be a bounded rectangle. There exist
$t_{J}(R)>0$ and numbers $D_{J}(a,R)>0$, $a\in\mathcal{A}$, such
that 
\[
\sum_{a\in\mathcal{A}}D_{J}(a,R)<\infty,\qquad\sum_{n\ge1}\frac{1}{n}W(n,[a],t;{\bf f},m,R)\le D_{J}(a,R)\frac{e^{tH_{\mathbf{f}}(m)}}{t^{3/2}}
\]
for every $a\in\mathcal{A}$, $m\in J$, and $t\ge t_{J}(R)$. 
\end{thm}

\begin{rem}
This summable bound supplies the missing ingredient for passing from
the fixed-cylinder asymptotic in \cite[Theorem 6.1]{KMcorrleation}
to a global asymptotic; see \cite[Remark 6.4]{KMcorrleation}.
\end{rem}

\subsection{Proof of Theorem~\ref{thm:global-counting-M}}

Assume Theorem~\ref{thm:W-summability}. Write $R_{\pm\epsilon}$
for the rectangles obtained by enlarging or shrinking each coordinate
interval by $\epsilon$. The periodic/preimage comparison of \cite[Proposition 4.1]{KMcorrleation}
has a distortion $\epsilon_{k}\to0$ depending only on $f,g,k$, not
on the slope. In particular 
\[
M_{[a]}(t;m,R)\le\sum_{n\ge1}\frac{1}{n}W(n,[a],t;\mathbf{f},m,R_{\epsilon_{1}}).
\]

\begin{lem}[Uniform coefficient and cusp bounds]
\label{lem:cusp-Gibbs} Let $J\subset\mathcal{S}(\mathbf{f})$ be
a compact interval. There is $C_{J}>0$, independent of the cylinder
and excursion length, such that 
\[
C_{p}(m)\le C_{J}\mu_{m}(p),\qquad\mu_{m}([q^{\ell}])\le C_{J}e^{-(a_{m}+b_{m})c_{\mathfrak{s}}\log(\ell+1)}\le C_{J}(\ell+1)^{-1-\kappa_{J}},
\]
for $m\in J$ and every type-2 letter $q^{\ell}$ of shape $\mathfrak{s}$,
where 
\[
\kappa_{J}=\min_{\mathfrak{s}}\inf_{m\in J}(a_{m}+b_{m})c_{\mathfrak{s}}-1>0.
\]
\end{lem}

\begin{proof}
We first bound the local coefficient by the measure of its cylinder.
The upper and lower bounds on $\mathsf{h}_{m}$ in Proposition~\ref{prop:compact-Gibbs}
give
\[
C_{p}(m)=\mathsf{h}_{m}(\ul z_{p})\nu_{m}(p)\le\frac{C_{J}}{h_{J}}\,\mu_{m}(p).
\]

Next, Theorem~\ref{thm:Hitchinpotentials}(3), Remark~\ref{rem:hitchinpotential}(1),
and Proposition~\ref{prop:shapes}(3) give
\[
f=c_{\mathfrak{s}}\log(\ell+1)+O(1),\qquad g=c_{\mathfrak{s}}\log(\ell+1)+O(1)
\]
on $[q^{\ell}]$, with errors bounded uniformly in $\ell$ and $\mathfrak{s}$.
Since $a_{m},b_{m}$ are bounded on $J$, the one-cylinder Gibbs bound
in Proposition~\ref{prop:compact-Gibbs} gives
\[
\mu_{m}([q^{\ell}])\le C^{\prime}_{J}(\ell+1)^{-(a_{m}+b_{m})c_{\mathfrak{s}}}
\]
for some $C^{\prime}_{J}>0$ independent of $m,\ell,\mathfrak{s}$.

Finally, we check that the exponent is uniformly greater than $1$.
For a positive exponent $\alpha$, the contribution of a fixed shape
$\mathfrak{s}$ to the one-letter series is comparable to $\sum_{\ell\ge1}(\ell+1)^{-\alpha c_{\mathfrak{s}}}$.
The finitely many type-1 letters contribute a finite sum, so $d(f)=\max_{\mathfrak{s}}1/c_{\mathfrak{s}}=1/\min_{\mathfrak{s}}c_{\mathfrak{s}}$.
On the other hand, $\mathbf{z}_{m}\in D$ implies $a_{m}+b_{m}>d(f)$.
By compactness of $J$ and finiteness of the shapes,
\[
\kappa_{J}:=\min_{\mathfrak{s}}\min_{m\in J}\bigl((a_{m}+b_{m})c_{\mathfrak{s}}-1\bigr)>0.
\]
This yields the bound $\mu_{m}([q^{\ell}])\le C^{\prime}_{J}(\ell+1)^{-1-\kappa_{J}}$.
\end{proof}

The preceding lemma controls the coefficients of the fixed-cylinder
asymptotics. We now bound the counts themselves on cylinders that
contain a letter outside a given finite set.
\begin{lem}
\label{lem:finitecore-1} Let $F\subset\mathcal{A}$ be finite and
let $\Lambda_{k}(F)$ consist of the $k$-cylinders using only letters
in $F$. For all sufficiently large $t$, 
\[
\sup_{m\in J}t^{3/2}e^{-tH_{\mathbf{f}}(m)}\sum_{p\notin\Lambda_{k}(F)}M_{p}(t;m,R)\le k\sum_{a\notin F}D_{J}(a,R_{\epsilon_{1}}).
\]
\end{lem}

\begin{proof}
A cylinder outside $\Lambda_{k}(F)$ has a letter outside $F$ in
one of its first $k$ positions. For each fixed $n$, 
\[
\mathbf{1}_{\{\exists\,0\le j<k:\ x_{j+1}\notin F\}}\le\sum^{k-1}_{j=0}\mathbf{1}_{\{x_{j+1}\notin F\}}.
\]
On $\mathrm{Fix}^{n}$, the map $\underline{x}\mapsto\sigma^{j}\underline{x}$
is a bijection and satisfies $S_{n}\mathbf{f}(\sigma^{j}\underline{x})=S_{n}\mathbf{f}(\underline{x})$.
It therefore takes the count with $x_{j+1}\notin F$ to the count
with $x_{1}\notin F$, preserving both the window and the weight $1/n$.
Summing over the $k$ positions gives 
\[
\sum_{p\notin\Lambda_{k}(F)}M_{p}(t;m,R)\le k\sum_{a\notin F}M_{[a]}(t;m,R).
\]
Repeated counting on the right only strengthens this upper bound.
The preceding periodic/preimage comparison and Theorem~\ref{thm:W-summability}
now give the assertion. All terms are nonnegative, so the sums may
be interchanged. 
\end{proof}

After bounding the contribution from cylinders outside $\Lambda_{k}(F)$,
we apply the fixed-cylinder asymptotic to the finitely many cylinders
in $\Lambda_{k}(F)$.
\begin{lem}
\label{lem:finitecore-2} For fixed $k,F$, uniformly for $m\in J$,
\[
K_{m}(R_{-\epsilon_{k}})\sum_{p\in\Lambda_{k}(F)}C_{p}(m)-o(1)\le t^{3/2}e^{-tH_{\mathbf{f}}(m)}\sum_{p\in\Lambda_{k}(F)}M_{p}(t;m,R)\le K_{m}(R_{\epsilon_{k}})\sum_{p\in\Lambda_{k}(F)}C_{p}(m)+o(1).
\]
\end{lem}

\begin{proof}
Apply \cite[Proposition 4.1]{KMcorrleation} for $n\ge k$ and Theorem~\ref{thm:A1}
to the finitely many cylinders. For $n<k$, each fixed $k$-cylinder
contains at most one $n$-periodic point and at most one preimage
of its chosen endpoint. Thus these finitely many candidates leave
the first-coordinate window for large $t$, independently of $m$. 
\end{proof}

We now combine the asymptotic on $\Lambda_{k}(F)$ with the bounds
on the discarded cylinders. The normalization of the local coefficients
then gives the global counting asymptotic.
\begin{thm}[Theorem~\ref{thm:global-counting-M}]
For every compact interval $J\subset\mathcal{S}(\mathbf{f})$ and
bounded rectangle $R$, 
\[
\sup_{m\in J}\left|t^{3/2}e^{-tH_{\mathbf{f}}(m)}M(t;\mathbf{f},m,R)-K_{m}(R)\right|\longrightarrow0.
\]
\end{thm}

\begin{proof}
We first estimate the sum of the local coefficients. Since $\nu_{m}(\mathsf{h}_{m})=1$,
the uniform Hölder bound in Proposition~\ref{prop:compact-Gibbs}
gives
\[
\sup_{m\in J}\left|\sum_{p\in\Lambda_{k}}C_{p}(m)-1\right|\le\sup_{m\in J}\sum_{p\in\Lambda_{k}}\int_{p}\bigl|\mathsf{h}_{m}(\underline{z}_{p})-\mathsf{h}_{m}(\underline{x})\bigr|\,d\nu_{m}(\underline{x})\le C_{J}\vartheta^{k}.
\]

We next bound the coefficient tail outside $\Lambda_{k}(F)$. By Lemma~\ref{lem:cusp-Gibbs},
$C_{p}(m)\le C_{J}\mu_{m}(p)$, and the one-cylinder masses have a
common summable bound for $m\in J$. Using shift invariance and the
union bound over the first $k$ coordinates, we obtain
\[
\sup_{m\in J}\sum_{p\in\Lambda_{k}\setminus\Lambda_{k}(F)}C_{p}(m)\le C_{J}k\sup_{m\in J}\mu_{m}\{x_{1}\notin F\}\longrightarrow0
\]
as $F$ increases to $\mathcal{A}$, for fixed $k$.

Fix $\xi>0$. First choose $k$ large enough that $C_{J}\vartheta^{k}<\xi$
and
\[
\sup_{m\in J}\bigl|K_{m}(R_{\pm\epsilon_{k}})-K_{m}(R)\bigr|<\xi.
\]
The second inequality holds because the density defining $K_{m}$
is uniformly bounded on a fixed bounded enlargement of $R$, and the
added or removed strips have area tending to zero. With this $k$
fixed, choose $F$ finite so that both the coefficient tail above
and
\[
k\sum_{a\notin F}D_{J}(a,R_{\epsilon_{1}})
\]
are less than $\xi$. The latter choice is possible by the summability
in Theorem~\ref{thm:W-summability}.

Now keep $k$ and $F$ fixed and let $t\to\infty$. Lemma~\ref{lem:finitecore-2}
gives the upper and lower estimates on $\Lambda_{k}(F)$, while Lemma~\ref{lem:finitecore-1}
bounds the normalized count outside $\Lambda_{k}(F)$ by $\xi$. The
normalization and the coefficient tail estimates give
\[
\sup_{m\in J}\left|\sum_{p\in\Lambda_{k}(F)}C_{p}(m)-1\right|\le2\xi.
\]
Since $K_{m}(R)$ is bounded on $J$, combining these estimates yields
\[
\limsup_{t\to\infty}\sup_{m\in J}\left|t^{3/2}e^{-tH_{\mathbf{f}}(m)}M(t;\mathbf{f},m,R)-K_{m}(R)\right|\le C_{J,R}\xi.
\]
Letting $\xi\downarrow0$ proves the assertion for open rectangles.

For rectangles with other boundary conventions, we bound the desired
count between the counts for slightly smaller and larger open rectangles.
The same strip-area estimate shows that their coefficients converge
uniformly to $K_{m}(R)$.
\end{proof}

\subsection{Proof of Theorem \ref{thm:W-summability}}

Recall that $\mathcal{S}({\bf f})$, the set of admissible slopes,
is an open interval (cf. \cite[Cor. 2.16]{KMcorrleation}) and $R=(\alpha_{1},\beta_{1})\times(\alpha_{2},\beta_{2})\subset\mathbb{R}^{2}$
is a bounded open rectangle. We prove the common summable upper bound
of Theorem~\ref{thm:W-summability} on a fixed compact interval $J\subset\mathcal{S}(\mathbf{f})$. 

The following fixed-cylinder bound is an immediate corollary of Theorem~\ref{thm:loc-est}.
We use it for the type-1 letters and for a representative of each
type-2 shape.
\begin{cor}
\label{thm:uniform-bound-S(f)} Let $J\subset\mathcal{S}({\bf f})$
be a compact interval and let $R$ be a bounded open rectangle. Fix
$p\in\Lambda_{k}$ and a non-periodic sample point $\underline{z}_{p}\in p$.
There are constants $C=C(p,J,R)>0$ and $T_{0}=T_{0}(p,J,R)>0$ such
that, for $m\in J$ and $T\ge T_{0}$, 
\[
\sum_{n\ge1}\frac{1}{n}W(n,p,T;m,R)\le C\frac{e^{TH_{\mathbf{f}}(m)}}{T^{3/2}}.
\]
The sample point is fixed throughout and its dependence is suppressed. 
\end{cor}

\begin{proof}
This follows from Theorem~\ref{thm:loc-est}, since the limiting
coefficient $C_{p}(m)K_{m}(R)$ is continuous and hence bounded on
$J$. 
\end{proof}

We use this corollary to estimate counts in shifted windows, which
account for the length contribution of type-2 letters in the proof
of Theorem~\ref{thm:W-summability}.
\begin{cor}
\label{cor:shifted-window} Fix a letter $a$, a non-periodic sample
point $\underline{z}_{a}\in[a]$, and a bounded open rectangle $R$.
Let $J\subset\mathcal{S}({\bf f})$ be a compact interval. There are
$\delta_{J}>0$, $T_{J}=T_{J}(a,R)>0$, and $C_{J}=C_{J}(a,R)>0$
such that, for $m\in J$, $T\ge T_{J}$, and $|u|\le\delta_{J}T$,
\[
\sum_{n\ge1}\frac{1}{n}\#\{\underline{x}\in[a]\cap\sigma^{-n}(\underline{z}_{a}):S_{n}\mathbf{f}(\underline{x})\in(T,mT-u)+R\}\le C_{J}\frac{e^{TH_{\mathbf{f}}(m)-b_{m}u}}{T^{3/2}},
\]
\end{cor}

\begin{proof}
Choose a compact interval $J'$ with $J\subset\operatorname{int}J'\subset J'\subset\mathcal{S}({\bf f})$
and $\delta_{J}>0$ such that $m'=m-u/T\in J'$ whenever $m\in J$
and $|u|\le\delta_{J}T$. Apply Corollary~\ref{thm:uniform-bound-S(f)}
on $J'$. By Lemma~\ref{lem:H_m'=00003D000026H_m''}, concavity and
$H_{\mathbf{f}}'(m)=b_{m}$ give 
\[
TH_{\mathbf{f}}(m')\le TH_{\mathbf{f}}(m)+Tb_{m}(m'-m)=TH_{\mathbf{f}}(m)-b_{m}u.
\]
This proves the estimate. 
\end{proof}

We now prove Theorem~\ref{thm:W-summability}. Corollary~\ref{thm:uniform-bound-S(f)}
controls the finitely many type-1 letters, while Corollary~\ref{cor:shifted-window}
lets us account for the length contribution of a type-2 letter by
shifting the counting window.
\begin{proof}[Proof of Theorem~\ref{thm:W-summability}]
For two endpoints in the same one-cylinder, replacing the tail after
the first $n$ symbols gives a bijection of the corresponding preimages.
The two Birkhoff sums differ by at most $\sum_{j\ge1}\operatorname{var}_{j}(f)$
and $\sum_{j\ge1}\operatorname{var}_{j}(g)$, respectively, uniformly
in the cylinder and $n$. Enlarging $R$ by these fixed amounts therefore
transfers any upper bound between the two choices. We may consequently
use the following coherent endpoints.

Fix $\mathfrak{s}\in\mathfrak{S}$ and use the notation $q^{\ell}=q^{\ell}_{\mathfrak{s}}$
and $q=q^{1}$ introduced before Proposition \ref{prop:shapes}. Choose
a common admissible non-periodic tail $\underline{z}_{\mathfrak{s}}$
and endpoints $\underline{z}_{q^{\ell}}=q^{\ell}\underline{z}_{\mathfrak{s}}$.
The map 
\[
q^{\ell}y_{2}\cdots y_{n}q^{\ell}\underline{z}_{\mathfrak{s}}\longmapsto qy_{2}\cdots y_{n}q\underline{z}_{\mathfrak{s}}
\]
is injective and admissible, by Proposition~\ref{prop:shapes}(1)--(2),
since replacing a letter by another of the same shape preserves both
incoming and outgoing transitions. (The formula for $n=1$ is interpreted
without the middle word.) Put $\lambda_{\ell}=c_{\mathfrak{s}}\log(\ell+1)$.
By Theorem~\ref{thm:Hitchinpotentials}(3), Remark~\ref{rem:hitchinpotential}(1),
and $r(q^{\ell})=\ell+1$, for $h=f,g$, 
\[
\left|h(\underline{y}^{\ell})-\lambda_{\ell}\right|\le C,\qquad\left|h(\underline{y}^{1})\right|\le C.
\]
For $2\le j\le n$, the sequences $\sigma^{j-1}\underline{y}^{\ell}$
and $\sigma^{j-1}\underline{y}^{1}$ agree in their first $n-j+1$
symbols. Hence 
\[
\begin{aligned} & \left|S_{n}h(\underline{y}^{\ell})-S_{n}h(\underline{y}^{1})-\lambda_{\ell}\right|\\
 & \quad\le\left|h(\underline{y}^{\ell})-h(\underline{y}^{1})-\lambda_{\ell}\right|+\sum^{n}_{j=2}\left|h(\sigma^{j-1}\underline{y}^{\ell})-h(\sigma^{j-1}\underline{y}^{1})\right|\\
 & \quad\le2C+\sum^{n}_{j=2}\operatorname{var}_{n-j+1}(h)\le2C+\sum_{r\ge1}\operatorname{var}_{r}(h).
\end{aligned}
\]
Local Hölder continuity therefore gives a common constant 
\[
E:=2C+\max_{h\in\{f,g\}}\sum_{r\ge1}\operatorname{var}_{r}(h)<\infty,
\]
independent of $\ell,n,m$ and the shape; the same $C$ works for
the finitely many shapes. Thus $\left|S_{n}h(\underline{y}^{\ell})-S_{n}h(\underline{y}^{1})-\lambda_{\ell}\right|\le E$
for both roof functions. Consequently 
\[
W(n,[q^{\ell}],t;m,R)\le\#\{\underline{x}\in[q]\cap\sigma^{-n}(\underline{z}_{q}):S_{n}\mathbf{f}(\underline{x})\in(t-\lambda_{\ell},mt-\lambda_{\ell})+R_{E}\}.
\]
Choose $\xi>0$ with $\xi\sup_{m\in J}|1-m|<\delta_{J}$, where $\delta_{J}$
is supplied by Corollary~\ref{cor:shifted-window} for the finitely
many representatives and $R_{E}$. Set $T=t-\lambda_{\ell}$.

If $\lambda_{\ell}\le\xi T$, then $T\ge t/(1+\xi)$ and $u=(1-m)\lambda_{\ell}$
satisfies $|u|<\delta_{J}T$. Corollary~\ref{cor:shifted-window}
gives, for a common sufficiently large $t$, 
\[
\sum_{n}\frac{W(n,[q^{\ell}],t;m,R)}{n}\le C_{J}\frac{e^{TH_{\mathbf{f}}(m)-b_{m}u}}{T^{3/2}}\le C_{J}e^{-(a_{m}+b_{m})\lambda_{\ell}}\frac{e^{tH_{\mathbf{f}}(m)}}{t^{3/2}}.
\]
Here $TH_{\mathbf{f}}(m)-b_{m}u=tH_{\mathbf{f}}(m)-(a_{m}+b_{m})\lambda_{\ell}$.

If $\lambda_{\ell}>\xi T$, then $t<(1+\xi^{-1})\lambda_{\ell}$.
Since $f\ge c$, a counted period satisfies $n\le(t+\sup_{R}v_{1})/c$.
The argument of \cite[Lemma 4.7]{KMcorrleation}, Proposition~\ref{prop:compact-Gibbs},
and Lemma~\ref{lem:cusp-Gibbs} give 
\[
W(n,[q^{\ell}],t;m,R)\le C_{J}e^{tH_{\mathbf{f}}(m)}\mu_{m}([q^{\ell}]),\qquad\mu_{m}([q^{\ell}])\le C_{J}e^{-(a_{m}+b_{m})\lambda_{\ell}}.
\]
Using $1/n\le1$, summing the at most $C_{R}(t+1)$ possible periods,
and assuming $t\ge1$, we obtain 
\[
\sum_{n}\frac{W(n,[q^{\ell}],t;m,R)}{n}\le C_{J}(1+\lambda_{\ell})^{5/2}e^{-(a_{m}+b_{m})\lambda_{\ell}}\frac{e^{tH_{\mathbf{f}}(m)}}{t^{3/2}}.
\]
This also covers $T\le0$.

Lemma~\ref{lem:cusp-Gibbs} supplies the common exponent $\kappa_{J}>0$.
Both cases are bounded by the required expression with 
\[
D_{J}(q^{\ell},R)=C_{J}\frac{(1+\log(\ell+1))^{5/2}}{(\ell+1)^{1+\kappa_{J}}}.
\]
This is summable in $\ell$ and in the finitely many shapes. Take
the maximum of the finitely many constants and time thresholds, and
add the finite-letter bounds. 
\end{proof}

\subsection{Primitive orbits and central scaling}

Write $N(t,m;R)$ for the number of primitive symbolic orbits whose
pair of period sums belongs to $t(1,m)+R$. By the coding correspondence
in \cite[Theorem 9.3(2)]{BCKMcounting}, this is also the number of
primitive hyperbolic conjugacy classes with the corresponding length
restriction. Orbits and conjugacy classes are oriented throughout;
no identification with the inverse class is made.
\begin{rem*}[Iterates and counting weights]
\label{rem:orbit-weights} Write a hyperbolic element as $\gamma=\gamma^{j}_{0}$,
where $\gamma_{0}$ is primitive and $j\ge1$. If the corresponding
primitive symbolic orbit has least period $n_{0}$, it has exactly
$n_{0}$ distinct points. Its $j$-fold iterate is counted in $\operatorname{Fix}^{jn_{0}}$,
and therefore contributes 
\[
\frac{n_{0}}{jn_{0}}=\frac{1}{j}
\]
to $M(t;\mathbf{f},m,R)$ when its period sums lie in the window.
In contrast, $N(t,m;R)$ counts only primitive orbits, each with weight
$1$; counting all hyperbolic conjugacy classes would assign weight
$1$ also to every proper power. Thus $M-N$ consists of proper powers
with weights $1/j$. Both this difference and the difference between
$M$ and the unweighted count of all classes are bounded by the unweighted
number of proper powers. The following lemma controls that number
uniformly. 
\end{rem*}
\begin{lem}
\label{lem:proper-powers} Let $J\subset\mathcal{S}(\mathbf{f})$
be a compact interval. The difference between $M(t;\mathbf{f},m,R)$
and $N(t,m;R)$ is uniformly exponentially negligible after normalization
by $t^{3/2}e^{-tH_{\mathbf{f}}(m)}$. 
\end{lem}

\begin{proof}
We follow the proper-power argument preceding \cite[Corollary 1.1]{BCKMcounting},
using Proposition~\ref{prop:compact-Gibbs} to make the bound uniform
in $m\in J$. Since $\mathbf{z}_{m}=(-a_{m},-b_{m})\in D$, we have
$\inf_{\Sigma^{+}}(a_{m}f+b_{m}g)>0$. Hence 
\[
H_{\mathbf{f}}(m)=a_{m}+mb_{m}=\frac{\int(a_{m}f+b_{m}g)\,d\mu_{m}}{\int f\,d\mu_{m}}>0,\qquad\min_{m\in J}H_{\mathbf{f}}(m)>0.
\]

Consider a primitive symbolic orbit of least period $n$, and let
$\underline{x}$ be one of its $n$ points. Its $j$-fold iterate,
$j\ge2$, lies in the counting window precisely when 
\[
jS_{n}\mathbf{f}(\underline{x})\in t\mathbf{m}+R.
\]
The primitive orbit itself need not lie in this window: its period
sums lie in $(t\mathbf{m}+R)/j$. Thus the issue is the contribution
of shorter primitive orbits whose iterates enter the window.

Fix $(j,n)$. For an upper bound, enlarge the set of points of least
period $n$ to all of $\mathrm{Fix}^{n}$. Set 
\[
C_{J,R}=\sup_{m\in J,\,\mathbf{v}\in R}|a_{m}v_{1}+b_{m}v_{2}|<\infty.
\]
For every point in the enlarged set satisfying the window condition,
\[
a_{m}S_{n}f(\underline{x})+b_{m}S_{n}g(\underline{x})\le\frac{tH_{\mathbf{f}}(m)+C_{J,R}}{j}.
\]
Each $n$-cylinder contains at most one point of $\mathrm{Fix}^{n}$,
so Proposition~\ref{prop:compact-Gibbs} gives 
\[
\sum_{\underline{x}\in\mathrm{Fix}^{n}}e^{-a_{m}S_{n}f(\underline{x})-b_{m}S_{n}g(\underline{x})}\le Q_{J}\sum_{p\in\Lambda_{n}}\mu_{m}(p)=Q_{J}.
\]
Consequently, 
\[
\#\{\underline{x}\in\mathrm{Fix}^{n}:jS_{n}\mathbf{f}(\underline{x})\in t\mathbf{m}+R\}\le Q_{J}\exp\!\left(\frac{tH_{\mathbf{f}}(m)+C_{J,R}}{j}\right).
\]
This also bounds the number of primitive orbits of least period $n$
whose $j$-fold iterates enter the window, since each such orbit contributes
$n\ge1$ points.

Since $f\ge c>0$, any contributing pair satisfies 
\[
jnc\le t+\sup_{\mathbf{v}\in R}v_{1}.
\]
There are at most $C_{R}(t+1)^{2}$ possible pairs $(j,n)$. Now use
$j\ge2$ and $H_{\mathbf{f}}(m)>0$ to bound each of their contributions
by $C_{J,R}e^{tH_{\mathbf{f}}(m)/2}$. Since an iterated orbit has
weight $1/j\le1$ in $M$, we obtain 
\[
0\le M(t;\mathbf{f},m,R)-N(t,m;R)\le C_{J,R}(t+1)^{2}e^{tH_{\mathbf{f}}(m)/2}.
\]
The same bound holds for the unweighted number of proper powers. Multiplication
by $t^{3/2}e^{-tH_{\mathbf{f}}(m)}$ and $\min_{J}H_{\mathbf{f}}>0$
prove uniform exponential negligibility.
\end{proof}

With the contribution of proper powers controlled, we can pass from
the weighted symbolic count in Theorem~\ref{thm:global-counting-M}
to the primitive geometric count in Theorem~\ref{thm:global-asymptotic}.
\begin{proof}[Proof of Theorem~\ref{thm:global-asymptotic}]
Use the coding and length identity in Theorems \ref{thm:coding}
and \ref{thm:Hitchinpotentials}(1). By \cite[Lemma 7.3]{KMcorrleation},
the nonconjugacy assumption in $\mathrm{PGL}(d,\mathbb{R})$ ensures
that the associated roof functions are independent. Apply Theorem~\ref{thm:global-counting-M}
and Lemma~\ref{lem:proper-powers}. Using the geometric--symbolic
identifications in the introduction, this proves the compact-uniform
geometric asymptotic, with the same $K_{m}(R)$. 
\end{proof}

We next study fluctuations near the typical slope $m_{0}$, where
the correlation number attains its maximum. The local central limit
theorem comes from expanding $H_{\mathbf{f}}$ at this slope.

Put $\mu=\mu_{-h_{f}f}$, $m_{0}=\int g\,d\mu/\int f\,d\mu$, and
$V=V_{m_{0}}$. Then $a_{m_{0}}=h_{f}$, $b_{m_{0}}=0$, and Lemma~\ref{lem:H_m'=00003D000026H_m''}
gives 
\begin{equation}
H_{\mathbf{f}}(m_{0}+v)=h_{f}-\frac{v^{2}}{2V}+O(|v|^{3}).\label{eq:H_(m)_CLT}
\end{equation}

\begin{thm}[Local central limit theorem]
\label{thm:CLT-simpler}\label{thm:local-clt} Let $R$ be a fixed
bounded rectangle with nonempty interior. For every $L<\infty$, 
\[
\sup_{|y|\le L}\left|\frac{t^{3/2}e^{-h_{f}t}N(t,m_{0}+y/\sqrt{t};R)}{K_{m_{0}}(R)e^{-y^{2}/(2V)}}-1\right|\longrightarrow0.
\]
The same assertion holds with $M$ in place of $N$. 
\end{thm}

\begin{proof}
Choose a compact interval $J\subset\mathcal{S}(\mathbf{f})$ with
$m_{0}\in\operatorname{int}J$ and apply Theorem~\ref{thm:global-counting-M}
with $m=m_{0}+y/\sqrt{t}$. For sufficiently large $t$, these slopes
lie in $J$ uniformly for $|y|\le L$. The theorem gives, uniformly
on this range, 
\[
M(t;\mathbf{f},m_{0}+y/\sqrt{t},R)=\frac{e^{tH_{\mathbf{f}}(m_{0}+y/\sqrt{t})}}{t^{3/2}}\bigl(K_{m_{0}+y/\sqrt{t}}(R)+o(1)\bigr).
\]

The Taylor expansion in Equation~\eqref{eq:H_(m)_CLT} gives $t(H_{\mathbf{f}}(m_{0}+y/\sqrt{t})-h_{f})=-y^{2}/(2V)+O_{L}(t^{-1/2})$,
while continuity gives $K_{m_{0}+y/\sqrt{t}}(R)\to K_{m_{0}}(R)>0$
uniformly. This proves the assertion for $M$.

Lemma~\ref{lem:proper-powers} shows that the difference between
$M$ and $N$ is exponentially negligible after normalization by $t^{3/2}e^{-tH_{\mathbf{f}}(m)}$,
uniformly for $m\in J$. Since $t(H_{\mathbf{f}}(m_{0}+y/\sqrt{t})-h_{f})$
is uniformly bounded for $|y|\le L$, the same difference is negligible
after normalization by $t^{3/2}e^{-h_{f}t}$. This gives the assertion
for $N$.
\end{proof}

To pass from the local central limit theorem to a statement about
the distribution of fluctuations, we first record the total number
of primitive orbits in a fixed $f$-length window.

For fixed $\alpha<\beta$, consider the primitive orbits with $\ell_{f}\in t+(\alpha,\beta)$.
By \cite[Theorem A and Corollary 1.1]{BCKMcounting}, applied at $t+\alpha$
and $t+\beta$ (endpoint conventions follow by arbitrarily small fixed
enlargements and shrinkages), their number is 
\begin{equation}
\#\{\gamma\text{ primitive}:\ell_{f}(\gamma)-t\in(\alpha,\beta)\}\sim\frac{e^{h_{f}t}}{t}\int^{\beta}_{\alpha}e^{h_{f}v}\,dv.\label{eq:scalar-shell}
\end{equation}
The analogous cumulative count is asymptotic to $e^{h_{f}t}/(h_{f}t)$.

Summing the local estimates from Theorem~\ref{thm:local-clt} and
normalizing by the one-variable count gives the following central
limit theorem.
\begin{cor}[Central limit theorem]
\label{cor:ordinary-clt} For every bounded interval $B\subset\mathbb{R}$,
\[
\frac{\#\left\{ \gamma\text{ primitive}:\ \ell_{f}(\gamma)-t\in(\alpha,\beta),\ \frac{\ell_{g}(\gamma)-m_{0}\ell_{f}(\gamma)}{\sqrt{\ell_{f}(\gamma)}}\in B\right\} }{\#\{\gamma\text{ primitive}:\ \ell_{f}(\gamma)-t\in(\alpha,\beta)\}}\longrightarrow\frac{1}{\sqrt{2\pi V}}\int_{B}e^{-y^{2}/(2V)}\,dy.
\]
The same limit holds with $\sqrt{t}$ instead of $\sqrt{\ell_{f}(\gamma)}$,
and with $\ell_{f}\le t$ in both counting sets instead of the fixed
window. Here $\gamma$ denotes a primitive orbit, or equivalently
its oriented hyperbolic conjugacy class. 
\end{cor}

\begin{proof}
We first prove the central limit theorem in the fixed $f$-length
window $t+(\alpha,\beta)$. Fix $\Delta>0$ and partition the $g$-coordinate
into half-open intervals of length $\Delta$, with left endpoints
$m_{0}t+y_{j,t}\sqrt{t}$. Consecutive values of $y_{j,t}$ differ
by $\Delta/\sqrt{t}$. The boundary argument in the proof of Theorem~\ref{thm:global-counting-M}
allows us to use these half-open intervals.

For a bounded interval $B$, Theorem~\ref{thm:local-clt} applies
uniformly to the cells with $y_{j,t}\in B$. Since
\[
K_{m_{0}}\bigl((\alpha,\beta)\times[0,\Delta)\bigr)=\frac{\Delta}{\sqrt{2\pi V}}\int^{\beta}_{\alpha}e^{h_{f}v}\,dv,
\]
summing the local estimates and dividing by~\eqref{eq:scalar-shell}
gives a Riemann sum with mesh $\Delta/\sqrt{t}$. The errors from
the $O(\sqrt{t})$ cells sum to $o(1)$ after normalization. The at
most two cells that meet an endpoint of $B$ contribute $O(t^{-1/2})$.

This proves convergence on bounded intervals for $(\ell_{g}-m_{0}t)/\sqrt{t}$.
Taking $B=[-L,L]$ and then letting $L\to\infty$ gives tightness.
On the fixed $f$-length window, $\ell_{f}-t$ is bounded and $\ell_{f}/t\to1$
uniformly. Thus we may replace $m_{0}t$ by $m_{0}\ell_{f}$ and $\sqrt{t}$
by $\sqrt{\ell_{f}}$ without changing the limit.

For the cumulative count, fix a positive integer $L$ and partition
the last $L$ units of length into windows $(t-j-1,t-j]$, $0\le j<L$.
The fixed-window CLT applies to each of these finitely many windows,
and their weights in the cumulative count tend to $(1-e^{-h_{f}})e^{-h_{f}j}$.
On their union, $\ell_{f}/t\to1$ uniformly, so either normalization
gives the same limit. The omitted orbits with $\ell_{f}\le t-L$ have
limiting proportion $e^{-h_{f}L}$. Letting $t\to\infty$ first and
then $L\to\infty$ proves the cumulative version.
\end{proof}

We now return to the weighted symbolic counts to prove the corresponding
local and ordinary central limit theorems.
\begin{proof}[Proof of Theorem~\ref{thm:CLT-symbolic}]
This is the $M$ version of Theorem~\ref{thm:local-clt}. 
\end{proof}

The partition argument used for Corollary~\ref{cor:ordinary-clt}
also applies to the weighted symbolic count.
\begin{proof}[Proof of Corollary~\ref{cor:CLT-ordinary-symbolic}]
For the fixed $f$-window, sum the local estimates for $M$ from
Theorem~\ref{thm:CLT-symbolic} and normalize by the one-variable
weighted count for the same window, obtained from \cite[Theorem A]{BCKMcounting}.

On this window, $S_{n}f-t$ is bounded, so replacing $m_{0}t$ by
$m_{0}S_{n}f$ changes the normalized variable by $O(t^{-1/2})$.
Also, $S_{n}f/t\to1$ uniformly, so the limit is unchanged when $\sqrt{t}$
is replaced by $\sqrt{S_{n}f}$.

For the cumulative version, apply the fixed-window result to the last
$L$ units of $f$-length as in the proof of Corollary~\ref{cor:ordinary-clt}.
The one-variable weighted asymptotic gives the same bound on the omitted
proportion. Letting $t\to\infty$ first and then $L\to\infty$ gives
the result with $S_{n}f\le t$ in both counts.
\end{proof}

Finally, the coding used in Theorem~\ref{thm:global-asymptotic}
transfers the local and ordinary central limit theorems to primitive
hyperbolic conjugacy classes.
\begin{proof}[Proof of Theorem~\ref{thm:CLT}]
Apply Theorem~\ref{thm:local-clt} and the geometric coding used
in Theorem~\ref{thm:global-asymptotic}. 
\end{proof}

\begin{proof}[Proof of Corollary~\ref{cor:CLT-ordinary-geom}]
Apply Corollary~\ref{cor:ordinary-clt} and the same geometric coding. 
\end{proof}

\smallskip{}

\appendix

\section{A uniform fixed-cylinder local limit theorem}\label{sec:A-uniform-version}

In this appendix, we use the setup of Kao and Martone \cite{KMcorrleation}.
Let $(\Sigma^{+},\sigma)$ be a topologically mixing countable state
Markov shift with BIP property. Let $f,g$ be independent, bounded
below by a common positive constant, locally Hölder continuous potentials
satisfying $||f-g||_{\infty}<\infty$, and each with a strong entropy
gap at infinity. Write ${\mathbf{f}}=(f,g)$,${\mathbf{m}}=(1,m)$,
and 
\[
\begin{gathered}\mathbb{P}({\mathbf{z}})=P(\langle{\mathbf{z}},{\mathbf{f}}\rangle),\quad{\mathbf{z}}_{m}=(-a_{m},-b_{m}),\quad\mathbb{P}({\mathbf{z}}_{m})=0,\\
{\mathbf{x}}_{m}=\nabla\mathbb{P}({\mathbf{z}}_{m})={\mathbf{m}}/t_{m},\quad H_{\mathbf{f}}(m)=a_{m}+mb_{m}.
\end{gathered}
\]
Let $J\subset\mathcal{S}({\mathbf{f}})$ be a compact interval. Fix
a cylinder $p\in\Lambda_{k}$ and choose a non-periodic $\underline{z}_{p}\in p$.
Set $C_{p}({\mathbf{z}})=\mathsf{h}_{\mathbf{z}}(\underline{z}_{p})\nu_{\mathbf{z}}(p)$
with $\nu_{\mathbf{z}}(\mathsf{h}_{\mathbf{z}})=1$.

We use independence as in \cite[Section 2.2]{KMcorrleation}: a real
linear combination $af+bg$ is arithmetic only when $a=b=0$.

We regard $W(n,p,\cdot)$ as the counting measure 
\[
W(n,p,\cdot)=\sum_{\underline{y}\in p,\sigma^{n}\underline{y}=\underline{z}_{p}}\delta_{S_{n}\mathbf{f}(\underline{y})}.
\]
 Fix $\mathbf{z}\in D$. For every nonempty bounded Borel set $B$,
\[
W(n,p,B)\le\left(\sup_{\mathbf{v}\in B}e^{-\langle\mathbf{z},\mathbf{v}\rangle}\right)\bigl(\mathcal{L}^{n}_{\langle\mathbf{z},\mathbf{f}\rangle}\mathbf{1}_{p}\bigr)(\underline{z}_{p}).
\]
 The supremum is finite because $B$ is bounded. With $u=\langle\mathbf{z},\mathbf{f}\rangle$,
Remark \ref{rem:domainD}(4) gives 
\[
\|\mathcal{L}_{u}\mathbf{1}\|_{\infty}\le\sum_{a\in\mathcal{A}}\sup_{x\in[a]}e^{u(x)}<\infty.
\]
 By positivity, $\|\mathcal{L}^{n}_{u}\mathbf{1}_{p}\|_{\infty}\le\|\mathcal{L}_{u}\mathbf{1}\|^{n}_{\infty}$,
so $W(n,p,\cdot)$ is locally finite.
\begin{thm}[Theorem \ref{thm:loc-est}]
\label{thm:A1} For each bounded rectangle $R$, as $t\to\infty$,
\begin{equation}
\sup_{m\in J}\left|t^{3/2}e^{-tH_{\mathbf{f}}(m)}\sum_{n\ge1}\frac{W(n,p,t{\mathbf{m}}+R)}{n}-\frac{C_{p}({\mathbf{z}}_{m})}{\sqrt{2\pi V_{m}}}\int_{R}e^{-\langle{\mathbf{z}}_{m},{\mathbf{v}}\rangle}\,d{\mathbf{v}}\right|\longrightarrow0,\label{eq:target}
\end{equation}
where $V_{m}=t_{m}\operatorname{Var}(g-mf,\mu_{m})>0$, as in Lemma
\ref{lem:H_m'=00003D000026H_m''}.
\end{thm}

We make the negligible-period estimates uniform on compact intervals
of slopes and use the zero-frequency calculation and Gaussian period
summation from \cite[Section 6]{KMcorrleation}.
\begin{rem*}
In the proof of \cite[Lemma 6.14, Section 6.3]{KMcorrleation}, equation
(6.12) estimates the Fourier integral over $\Omega^{c}$ separately
for each period. Nonzero constant-phase resonances require cancellation
after summing over periods, as shown in Lemma~\ref{lem:nonzero}.
Taking $J=\{m\}$ in Theorem~\ref{thm:A1} gives the fixed-cylinder
asymptotic with the corrected coefficient in Remark~\ref{rem:fixed-cylinder-asymptotic}(2).
The global exponential growth rates in \cite[Theorems 1.1, 1.3, and 1.6]{KMcorrleation}
are unchanged.
\end{rem*}

\subsection{Negligible parts}
\begin{lem}[$n<k$]
\label{lem:short} There are $C,\zeta,T>0$, depending on $J,k,R$,
such that 
\[
\sup_{m\in J}e^{-tH_{\mathbf{f}}(m)}\sum_{p\in\Lambda_{k}}\sum_{1\le n<k}\frac{W(n,p,t{\bf m}+R)}{n}\leq Ce^{-\zeta t}
\]
for $t>T$. 
\end{lem}

\begin{proof}
For a counted point write $S_{n}\mathbf{f}(\underline{x})=t(1,m)+\mathbf{v}$,
$\mathbf{v}\in R$. For $n<k$ this implies 
\begin{equation}
t|m-1|\le k\|g-f\|_{\infty}+C_{R},\qquad C_{R}=\sup_{\mathbf{v}\in R}|v_{2}-v_{1}|.\label{eq:n<k-upbbd}
\end{equation}
If $1\notin J$, compactness and \eqref{eq:n<k-upbbd} make every
such count zero for large $t$, simultaneously for all $p$ and $m\in J$.

If $1\in J$, then $(-a_{1},-b_{1})\in D$ gives $H_{\mathbf{f}}(1)=a_{1}+b_{1}>d(f)$.
Put 
\[
b=\frac{H_{\mathbf{f}}(1)+d(f)}{2},\qquad\zeta=\frac{H_{\mathbf{f}}(1)-d(f)}{4}.
\]
Choose $\delta>0$ so that $|H_{\mathbf{f}}(m)-H_{\mathbf{f}}(1)|<\zeta$
for $m\in J$, $|m-1|<\delta$. The scalar estimate in the proof of
\cite[Lemma 4.4]{KMcorrleation} then gives 
\[
\sum_{p\in\Lambda_{k}}W(n,p,t\mathbf{m}+R)\le C_{k,b,R}e^{bt}\le C_{k,b,R}e^{t(H_{\mathbf{f}}(m)-\zeta)},\qquad1\le n<k.
\]
Outside this neighborhood, \eqref{eq:n<k-upbbd} makes all counts
zero once $t>(k\|g-f\|_{\infty}+C_{R})/\delta$. Sum over the finitely
many $n<k$, using $1/n\le1$. The case $k=1$ is empty. 
\end{proof}

The next estimate, analogous to \cite[Lemma 5.3]{KMcorrleation},
shows that when $n/t$ stays away from $t_{m}$, its contribution
is negligible.
\begin{lem}
\label{lem:tails} For sufficiently small $\varepsilon_{0}>0$ and
every fixed $0<\varepsilon\le\varepsilon_{0}$, there are $C_{\varepsilon},\chi_{\varepsilon},T_{\varepsilon}>0$
such that 
\begin{equation}
\sup_{m\in J}e^{-tH_{\mathbf{f}}(m)}\sum_{p\in\Lambda_{k}}\sum_{\substack{n\ge k\\
|n/t-t_{m}|\ge\varepsilon
}
}W(n,p,t{\mathbf{m}}+R)\le C_{\varepsilon}e^{-\chi_{\varepsilon}t},\qquad t\ge T_{\varepsilon}.\label{eq:tails}
\end{equation}
\end{lem}

\begin{proof}
The proof follows the same line as \cite[Lemma 5.3]{KMcorrleation}.

First we recall that \cite[Lemma 4.7]{KMcorrleation} showed for ${\mathbf{z}}\in D$,
\[
(\mathcal{L}^{n}_{\mathbf{z}}1_{p})(\underline{z}_{p})\le Q_{\mathbf{z}}\mu_{\mathbf{z}}(p)e^{n\mathbb{P}({\mathbf{z}})},\qquad n\ge k.
\]

So, 
\begin{align*}
W(n,p,t{\mathbf{m}}+R) & =\int_{\mathbb{R}^{2}}\mathbf{1}_{R}({\bf v}-t{\bf m})W(n,p,d{\bf v})\\
 & =e^{-t\langle{\bf z},{\bf m}\rangle}\int_{\mathbb{R}^{2}}\mathbf{1}_{R}({\bf v}-t{\bf m})e^{\langle{\bf z},{\bf v}\rangle}e^{-\langle{\bf z},\underset{\in R}{\underbrace{{\bf v}-t{\bf m}}}\rangle}W(n,p,d{\bf v})\\
 & \leq e^{-t\langle{\bf z},{\bf m}\rangle}B_{R}({\mathbf{z}})\underset{=\mathcal{L}^{n}_{\langle{\bf z},{\bf f}\rangle}\mathbf{1}_{p}(\underline{z}_{p})}{\underbrace{\int_{\mathbb{R}^{2}}e^{\langle{\bf z},{\bf v}\rangle}W(n,p,d{\bf v})}}\\
 & \leq B_{R}({\mathbf{z}})Q_{\mathbf{z}}\mu_{\mathbf{z}}(p)e^{n\mathbb{P}({\mathbf{z}})-t\langle{\mathbf{z}},{\mathbf{m}}\rangle}
\end{align*}
where $B_{R}({\mathbf{z}})=\sup_{{\mathbf{v}}\in R}e^{-\langle{\mathbf{z}},{\mathbf{v}}\rangle}$.

Next, choose $\varepsilon_{0}<\frac{1}{2}\min_{J}t_{m}$ so that the
local solutions of $\nabla\mathbb{P}(\mathbf{z})=\mathbf{m}/s$ lie
in $D$ whenever $m\in J$ and $|s-t_{m}|\le\varepsilon_{0}$. This
follows from the inverse function theorem and compactness. For $m_{*}\in J$,
set $t^{1}_{*}=t_{m_{*}}+\varepsilon$ and $t^{0}_{*}=t_{m_{*}}-\varepsilon$,
and choose $\mathbf{z}^{i}_{*}\in D$ by 
\[
\nabla\mathbb{P}(\mathbf{z}^{i}_{*})=\mathbf{m}_{*}/t^{i}_{*},\qquad i=0,1.
\]
The same local argument as in \cite[Lemma 5.3]{KMcorrleation} applies
on our enlarged domain: the pressure Hessian is positive definite
in a neighborhood of $\mathbf{z}_{m_{*}}$. It gives 
\[
\mathbb{P}(\mathbf{z}^{1}_{*})<0<\mathbb{P}(\mathbf{z}^{0}_{*}),\qquad t^{i}_{*}\mathbb{P}(\mathbf{z}^{i}_{*})-\langle\mathbf{z}^{i}_{*},\mathbf{m}_{*}\rangle<H_{\mathbf{f}}(m_{*}),\quad i=0,1.
\]
By the continuity of $m\to t_{m}$ and $m\to H_{\mathbf{f}}(m)$,
we know there exists a neighborhood $B_{m^{*}}$ of $m^{*}$ and $\chi_{*}>0$
such that for all $m\in B_{m^{*}}\cap J,$ we have 
\[
\begin{split} & (t_{m}+\varepsilon)\mathbb{P}({\mathbf{z}}^{1}_{*})-\langle{\mathbf{z}}^{1}_{*},{\mathbf{m}}\rangle\leq H_{\mathbf{f}}(m)-2\chi_{*},\\
 & (t_{m}-\varepsilon)\mathbb{P}({\mathbf{z}}^{0}_{*})-\langle{\mathbf{z}}^{0}_{*},{\mathbf{m}}\rangle\leq H_{\mathbf{f}}(m)-2\chi_{*}.
\end{split}
\]

For $m\in B_{m^{*}}\cap J$ and recall that $\sum_{p\in\Lambda_{k}}\mu_{{\bf {\bf z}^{i}_{*}}}(p)=1$
we have for $n\geq k$, 
\begin{align*}
\sum_{p\in\Lambda_{k}}\sum_{\substack{n\ge k\\
n/t\geq t_{m}+\varepsilon
}
}W(n,p,t{\mathbf{m}}+R) & \leq\sum_{\substack{n\ge k\\
n/t\geq t_{m}+\varepsilon
}
}\sum_{p\in\Lambda_{k}}B_{R}({{\bf z}^{1}_{*}})Q_{\mathbf{{\bf z}^{1}_{*}}}\mu_{\mathbf{{\bf z}^{1}_{*}}}(p)e^{n\mathbb{P}({\mathbf{{\bf z}^{1}_{*}}})-t\langle{\mathbf{{\bf z}^{1}_{*}}},{\mathbf{m}}\rangle}\\
 & =B_{R}({{\bf z}^{1}_{*}})Q_{\mathbf{{\bf z}^{1}_{*}}}e^{-t\langle{\mathbf{{\bf z}^{1}_{*}}},{\mathbf{m}}\rangle}\sum_{\substack{n\ge k\\
n/t\geq t_{m}+\varepsilon
}
}e^{n\mathbb{P}({\mathbf{{\bf z}^{1}_{*}}})}\\
 & \leq B_{R}({{\bf z}^{1}_{*}})Q_{\mathbf{{\bf z}^{1}_{*}}}e^{-t\langle{\mathbf{{\bf z}^{1}_{*}}},{\mathbf{m}}\rangle}\cdot\frac{e^{(t(t_{m}+\varepsilon))\mathbb{P}({\mathbf{{\bf z}^{1}_{*}}})}}{1-e^{\mathbb{P}({\mathbf{{\bf z}^{1}_{*}}})}}\\
 & =\frac{B_{R}({{\bf z}^{1}_{*}})Q_{\mathbf{{\bf z}^{1}_{*}}}}{1-e^{\mathbb{P}({\mathbf{{\bf z}^{1}_{*}}})}}e^{t\left((t_{m}+\varepsilon)\mathbb{P}({\mathbf{{\bf z}^{1}_{*}}})-\langle{\mathbf{{\bf z}^{1}_{*}}},{\mathbf{m}}\rangle\right)}\\
 & \leq\frac{B_{R}({{\bf z}^{1}_{*}})Q_{\mathbf{{\bf z}^{1}_{*}}}}{1-e^{\mathbb{P}({\mathbf{{\bf z}^{1}_{*}}})}}e^{t\left(H_{\mathbf{f}}(m)-2\chi_{*}\right)}.
\end{align*}
Similarly, we have 
\begin{align*}
\sum_{p\in\Lambda_{k}}\sum_{\substack{n\ge k\\
n/t\leq t_{m}-\varepsilon
}
}W(n,p,t{\mathbf{m}}+R) & \leq\frac{B_{R}({{\bf z}^{0}_{*}})Q_{\mathbf{{\bf z}^{0}_{*}}}}{1-e^{-\mathbb{P}({\mathbf{{\bf z}^{0}_{*}}})}}e^{t\left(H_{\mathbf{f}}(m)-2\chi_{*}\right)}.
\end{align*}
Lastly, as $J$ is compact, we can cover $J$ by a finite collection
of such $B_{m^{*}}$ and pick a uniform $\chi=\min\chi_{*}$ and uniform
$C=\max\left\{ \frac{B_{R}({{\bf z}^{1}_{*}})Q_{\mathbf{{\bf z}^{1}_{*}}}}{1-e^{\mathbb{P}({\mathbf{{\bf z}^{1}_{*}}})}}+\frac{B_{R}({{\bf z}^{0}_{*}})Q_{\mathbf{{\bf z}^{0}_{*}}}}{1-e^{-\mathbb{P}({\mathbf{{\bf z}^{0}_{*}}})}}\right\} $
over this finite subcover. 
\end{proof}

\subsection{Main terms}

From the above subsection, it remains to show: 
\begin{lem}
\label{lem:central-rectangle}We have 
\[
\begin{split}\lim_{\varepsilon\to0}\limsup_{t\to\infty}\sup_{m\in J}\Bigg| & t^{3/2}e^{-tH_{\mathbf{f}}(m)}\sum_{\substack{n\ge k\\
|n/t-t_{m}|<\varepsilon
}
}\frac{W(n,p,t{\bf m}+R)}{n}-\frac{C_{p}({\mathbf{z}}_{m})}{\sqrt{2\pi V_{m}}}\int_{R}e^{-\langle{\bf z}_{m},{\bf v}\rangle}d{\bf v}\Bigg|=0.\end{split}
\]
\end{lem}

To prove Lemma~\ref{lem:central-rectangle}, we follow the unsmoothing
strategy of \cite[Section 6]{KMcorrleation} and \cite{Lalley:1987df,Babillot:1998kh}.
First, we establish an estimate for the positive weighted counting
measures against test functions in $\mathcal{H}$ (Lemma~\ref{lem:central}).
We then recover the rectangle count by approximating $\mathbf{1}_{R}e^{-\langle\mathbf{z}_{m},\cdot\rangle}$
with functions in $\mathcal{H}$. The test-function estimate follows
by splitting the Fourier integral into a neighborhood of zero and
its complement, which are treated in Lemmas~\ref{lem:zero} and~\ref{lem:nonzero},
respectively.

Following \cite[Section 6.3]{KMcorrleation}, let $\mathcal{H}$ be
the linear span of the functions $e^{i\langle\mathbf{q},\cdot\rangle}u$,
where $\mathbf{q}\in\mathbb{R}^{2}$, $u\ge0$, and $\boldsymbol{\theta}\mapsto\widehat{u}(i\boldsymbol{\theta})$
belongs to $C^{N}_{c}(\mathbb{R}^{2})$ for $N\ge3$. We use the Fourier
convention 
\[
\widehat{u}(i{\boldsymbol{\theta}})=\int e^{i\langle{\boldsymbol{\theta}},{\mathbf{v}}\rangle}u({\mathbf{v}})\,d{\mathbf{v}},\qquad u({\mathbf{v}})=\frac{1}{(2\pi)^{2}}\int e^{-i\langle{\boldsymbol{\theta}},{\mathbf{v}}\rangle}\widehat{u}(i{\boldsymbol{\theta}})\,d{\boldsymbol{\theta}}.
\]
 In particular, $u$ is bounded and $\|\widehat{u}(i\cdot)\|_{1}<\infty$.
Three integrations by parts give $u(\mathbf{v})=O((1+|\mathbf{v}|)^{-3})$,
so $u\in L^{1}(\mathbb{R}^{2})$. The Gaussian comparison below uses
only a bounded first derivative of the factor multiplying the exponential.

We use the reduction to $\mathcal{H}$ in the proof of \cite[Lemma 6.5, Section 6.3]{KMcorrleation}
and apply the rectangle approximation preceding \cite[(6.3)]{KMcorrleation}
to the positive weighted measures. We fix the approximating functions,
let $t\to\infty$ and then $\varepsilon\downarrow0$, and finally
refine the approximations.

For uniformity in $m$, compactness of $J$ allows us to pass to a
subsequence $m_{j}\to m_{*}\in J$. A fixed nonnegative function in
$\mathcal{H}$ that majorizes the indicator of a bounded enlargement
of $R$ gives a uniform mass bound there by the test-function estimate.
The weights $e^{-\langle\mathbf{z}_{m_{j}},\cdot\rangle}$ converge
uniformly on this enlargement to $e^{-\langle\mathbf{z}_{m_{*}},\cdot\rangle}$.
The mass bound shows that replacing the varying weight by its limit
changes the integral over $R$ by a quantity tending to zero. Since
the limiting measure gives zero mass to $\partial R$, the rectangle
approximation applies with this fixed weight.

This reduces Lemma~\ref{lem:central-rectangle} to the following
test-function estimate.
\begin{lem}
\label{lem:central} For each fixed $u\in\mathcal{H}$, there exists
$C_{u}>0$, independent of $0<\varepsilon\le\varepsilon_{0}$, such
that for every fixed $\varepsilon$ in this range, 
\begin{equation}
\begin{split}\limsup_{t\to\infty}\sup_{m\in J}\Bigg| & t^{3/2}e^{-tH_{\mathbf{f}}(m)}\sum_{\substack{n\ge k\\
|n/t-t_{m}|<\varepsilon
}
}\frac{1}{n}\int_{\mathbb{R}^{2}}u({\mathbf{v}}-t{\mathbf{m}})e^{\langle{\mathbf{z}}_{m},{\mathbf{v}}-t{\mathbf{m}}\rangle}\,W(n,p,d{\mathbf{v}})\\
 & \qquad-\frac{C_{p}({\mathbf{z}}_{m})}{\sqrt{2\pi V_{m}}}\int_{\mathbb{R}^{2}}u({\mathbf{v}})\,d{\mathbf{v}}\Bigg|\le C_{u}\varepsilon.
\end{split}
\label{eq:central-test}
\end{equation}
\end{lem}

\noindent To prove Lemma~\ref{lem:central}, similar to \cite[Lemma 6.14]{KMcorrleation}
we split the Fourier integral into a neighborhood $\Omega=\{{\boldsymbol{\theta}}:|{\boldsymbol{\theta}}|<\delta\}$
of zero and its complement. We use separate estimates to estimate
the transfer operator on $\Omega$ and $\Omega^{c}$.

Fourier inversion and Fubini give the following identity. Absolute
integrability follows from $\|\widehat{u}(i\cdot)\|_{1}<\infty$ and
$|\mathcal{L}^{\,n}_{\langle\mathbf{z}_{m}-i\boldsymbol{\theta},\mathbf{f}\rangle}\mathbf{1}_{p}|\le\mathcal{L}^{\,n}_{\langle\mathbf{z}_{m},\mathbf{f}\rangle}\mathbf{1}_{p}$.
\begin{equation}
\begin{aligned} & \int e^{\langle\mathbf{z}_{m},\mathbf{v}-t\mathbf{m}\rangle}u(\mathbf{v}-t\mathbf{m})\,W(n,p,d\mathbf{v})\\
 & \quad=\frac{e^{tH_{\mathbf{f}}(m)}}{(2\pi)^{2}}\int\widehat{u}(i\boldsymbol{\theta})e^{it\langle\boldsymbol{\theta},\mathbf{m}\rangle}(\mathcal{L}^{\,n}_{\langle\mathbf{z}_{m}-i\boldsymbol{\theta},\mathbf{f}\rangle}\mathbf{1}_{p})(\underline{z}_{p})\,d\boldsymbol{\theta}.
\end{aligned}
\label{eq:inversion}
\end{equation}

\noindent Indeed, $-\langle{\mathbf{z}}_{m},{\mathbf{m}}\rangle=H_{\mathbf{f}}(m)$.

The real exponential weight makes Fourier inversion apply directly
to $u$, so only $\widehat{u}(i\boldsymbol{\theta})$ is used. No
off-axis extension, which $\mathcal{H}$ does not guarantee, is needed.
The Gaussian comparison and frequency estimates below apply to this
weighted identity.

In particular, the weighted counting expression in (\ref{eq:central-test})
decomposes exactly as 
\begin{equation}
\begin{split} & t^{3/2}e^{-tH_{\mathbf{f}}(m)}\sum_{\substack{n\ge k\\
|n/t-t_{m}|<\varepsilon
}
}\frac{1}{n}\int u({\mathbf{v}}-t{\mathbf{m}})e^{\langle{\mathbf{z}}_{m},{\mathbf{v}}-t{\mathbf{m}}\rangle}\,W(n,p,d{\mathbf{v}})\\
 & \quad=\frac{t^{3/2}}{(2\pi)^{2}}\sum_{\substack{n\ge k\\
|n/t-t_{m}|<\varepsilon
}
}\frac{1}{n}\left(\int_{\Omega}+\int_{\Omega^{c}}\right)\widehat{u}(i{\boldsymbol{\theta}})e^{it\langle{\boldsymbol{\theta}},{\mathbf{m}}\rangle}(\mathcal{L}^{\,n}_{\langle{\mathbf{z}}_{m}-i{\boldsymbol{\theta}},{\bf f}\rangle}\mathbf{1}_{p})(\underline{z}_{p})\,d{\boldsymbol{\theta}}.
\end{split}
\label{eq:frequency-split}
\end{equation}

The next two lemmas estimate these two contributions to the weighted
counting integral: the first gives the main term from $\Omega$, and
the second controls $\Omega^{c}$ after period summation. 
\begin{lem}
\label{lem:zero} For $\Omega=\{{\boldsymbol{\theta}}:|{\boldsymbol{\theta}}|<\delta\}$
and each fixed $u\in\mathcal{H}$, there is $C_{u}>0$ such that,
for every fixed $0<\varepsilon\le\varepsilon_{0}$, 
\begin{equation}
\begin{split}\limsup_{t\to\infty}\sup_{m\in J}\Bigg| & \frac{t^{3/2}}{(2\pi)^{2}}\sum_{\substack{n\ge k\\
|n/t-t_{m}|<\varepsilon
}
}\frac{1}{n}\int_{\Omega}\widehat{u}(i{\boldsymbol{\theta}})e^{it\langle{\boldsymbol{\theta}},{\mathbf{m}}\rangle}(\mathcal{L}^{\,n}_{\langle{\mathbf{z}}_{m}-i{\boldsymbol{\theta}},{\bf f}\rangle}\mathbf{1}_{p})(\underline{z}_{p})\,d{\boldsymbol{\theta}}\\
 & -\frac{C_{p}({\mathbf{z}}_{m})}{\sqrt{2\pi V_{m}}}\int u({\mathbf{v}})\,d{\mathbf{v}}\Bigg|\le C_{u}\varepsilon.
\end{split}
\label{eq:claim}
\end{equation}
The constant is independent of $\varepsilon$. 
\end{lem}

\begin{lem}
\label{lem:nonzero} For fixed $J,p,u$, there are $C,t_{0}>0$ such
that for $m\in J$, $0<\varepsilon\le\varepsilon_{0}$ and $t\ge t_{0}$,
\begin{equation}
\begin{split}\left|\frac{1}{(2\pi)^{2}}\sum_{\substack{n\ge k\\
|n/t-t_{m}|<\varepsilon
}
}\frac{1}{n}\int_{\Omega^{c}}\widehat{u}(i{\boldsymbol{\theta}})e^{it\langle{\boldsymbol{\theta}},{\mathbf{m}}\rangle}(\mathcal{L}^{\,n}_{\langle{\mathbf{z}}_{m}-i{\boldsymbol{\theta}},{\bf f}\rangle}\mathbf{1}_{p})(\underline{z}_{p})\,d{\boldsymbol{\theta}}\right|\le Ct^{-2}.\end{split}
\label{eq:nonzero}
\end{equation}
\end{lem}

\begin{proof}[Proof of Lemma~\ref{lem:central}, assuming Lemmas~\ref{lem:zero}
and \ref{lem:nonzero}]
By \eqref{eq:frequency-split}, the two terms are estimated in Lemmas~\ref{lem:zero}
and~\ref{lem:nonzero}, respectively. The first has limiting error
at most $C_{u}\varepsilon$, and the second is bounded by $Ct^{-1/2}$
after multiplication by $t^{3/2}$. This proves the assertion.
\end{proof}

The unsmoothing argument above now gives Lemma~\ref{lem:central-rectangle}
from the test-function estimate. We use the rectangle estimate to
finish the proof of Theorem~\ref{thm:A1}.
\begin{proof}[Proof of Theorem~\ref{thm:A1}]
Lemmas~\ref{lem:short} and \ref{lem:tails} make the omitted periods
negligible uniformly on $J$. Apply Lemma~\ref{lem:central-rectangle}
and let $\varepsilon\downarrow0$; the full count is independent of
$\varepsilon$.
\end{proof}

It remains to prove Lemmas~\ref{lem:zero} and~\ref{lem:nonzero}.

\subsection{The proof of Lemma~\ref{lem:zero}}

Analyticity of $m\mapsto{\mathbf{x}}_{m},{\mathbf{z}}_{m},t_{m}$
and compactness give $\varepsilon_{0}<\frac{1}{2}\min_{J}t_{m}$ and
a compact neighborhood $K_{J}\subset\nabla\mathbb{P}(D)$ such that
\begin{equation}
{\mathbf{m}}/s\in K_{J}\quad(m\in J,\ |s-t_{m}|\le\varepsilon_{0}),\qquad n\asymp_{J}t\quad\text{if }|n/t-t_{m}|<\varepsilon_{0}.\label{eq:compact}
\end{equation}
The corresponding local inverse images under $\nabla\mathbb{P}$ lie
in a common compact subset of $D$. On this set the analytic derivatives
have common bounds, and the Hessians have a common positive lower
bound.
\begin{proof}[Proof of Lemma~\ref{lem:zero}]
In the proof of \cite[Lemma 6.5]{KMcorrleation}, the equation $\nabla\mathbb{P}(\mathbf{z})=t\mathbf{m}/n$
determines a parameter that varies with $n/t$. Here we keep $\mathbf{z}_{m}$
fixed throughout the period sum to simplify the treatment of nonzero
resonances.

We apply the calculation over $\Omega$ in the proof of \cite[Lemma 6.5]{KMcorrleation}
with $\mathbf{z}=\mathbf{z}_{m}$ and $\mathbf{x}=\mathbf{x}_{m}=\mathbf{m}/t_{m}$.
The factor multiplying the exponential is $\widehat{u}(i\boldsymbol{\theta})C_{p}(\mathbf{z}_{m}-i\boldsymbol{\theta})$,
and we retain the phase $e^{i\langle t\mathbf{m}-n\mathbf{x}_{m},\boldsymbol{\theta}\rangle}$.

The phase has modulus one, so the absolute-integral bounds in \cite[Appendix B]{KMcorrleation}
still apply. The Taylor errors are controlled by the integrals of
$n|\boldsymbol{\theta}|^{3}e^{-cn|\boldsymbol{\theta}|^{2}}$ and
$|\boldsymbol{\theta}|e^{-cn|\boldsymbol{\theta}|^{2}}$, both of
order $n^{-3/2}$. This gives an error of at most $C_{u}(n^{-3/2}+\varrho^{n})$
uniformly on the range in \eqref{eq:compact}. There are at most $2\varepsilon t+2$
terms and $n\asymp_{J}t$. After summing with weight $t^{3/2}/n$,
the error has limsup at most $C_{u}\varepsilon$.

Put $A_{m}=\nabla^{2}\mathbb{P}(\mathbf{z}_{m})$ and $B_{m}=\mathbf{x}^{\top}_{m}A^{-1}_{m}\mathbf{x}_{m}$.
The resulting main sum is 
\[
\frac{C_{p}(\mathbf{z}_{m})\widehat{u}(0)t^{3/2}}{2\pi\sqrt{\det A_{m}}}\sum_{|n/t-t_{m}|<\varepsilon}\frac{1}{n^{2}}\exp\left[-\frac{B_{m}(n-tt_{m})^{2}}{2n}\right].
\]
 On writing $v=(n-tt_{m})/\sqrt{t}$, its exponent converges uniformly
on bounded $v$-sets to $-B_{m}v^{2}/(2t_{m})$; the tails have a
common bound $Ce^{-cv^{2}}$. Thus the uniform Gaussian summation
in \cite[Lemma 6.7]{KMcorrleation}, as used in \cite[Section 6.2, pp. 1785--1787]{KMcorrleation},
gives 
\[
\frac{C_{p}(\mathbf{z}_{m})\widehat{u}(0)}{\sqrt{2\pi t^{3}_{m}\det(A_{m})B_{m}}}.
\]
 The two-dimensional matrix identity and the pressure variance formula
yield 
\[
\begin{aligned}t^{3}_{m}\det(A_{m})B_{m} & =t_{m}\det(A_{m})\mathbf{m}^{\top}A^{-1}_{m}\mathbf{m}\\
 & =t_{m}(-m,1)A_{m}\begin{pmatrix}-m\\
1
\end{pmatrix}\\
 & =t_{m}\operatorname{Var}(g-mf,\mu_{m})=V_{m}.
\end{aligned}
\]
 Hence the limit is $C_{p}(\mathbf{z}_{m})(2\pi V_{m})^{-1/2}\int u$.
This identifies the Gaussian coefficient directly from the pressure
Hessian and completes the proof.
\end{proof}

\subsection{The proof of Lemma~\ref{lem:nonzero}}
\begin{proof}[Proof of Lemma~\ref{lem:nonzero}]
By \cite[Prop. 2.6, 2.8]{Kessebohmer:2017ke}, a resonant frequency
$\boldsymbol{\theta}_{0}$ admits 
\begin{equation}
e^{i\langle\boldsymbol{\theta}_{0},{\mathbf{f}}\rangle}=e^{i\beta_{\boldsymbol{\theta}_{0}}}\frac{\omega_{\boldsymbol{\theta}_{0}}}{\omega_{\boldsymbol{\theta}_{0}}\circ\sigma},\qquad|\omega_{\boldsymbol{\theta}_{0}}|=1.\label{eq:res}
\end{equation}
The modulus rigidity in \cite[Proposition 2.6]{Kessebohmer:2017ke}
and the RPF bounds on $\mathsf{h}_{\mathbf{z}}$ make $\omega_{\boldsymbol{\theta}_{0}}$
and its inverse bounded Hölder functions. Identity (\ref{eq:res})
does not depend on ${\mathbf{z}}$, so the same function and phase
work for every $m$. Independence implies $e^{i\beta_{\boldsymbol{\theta}_{0}}}\ne1$
whenever $\boldsymbol{\theta}_{0}\ne0$.

Indeed, if $e^{i\beta_{\boldsymbol{\theta}_{0}}}=1$, telescoping
\eqref{eq:res} at a periodic point gives $\langle\boldsymbol{\theta}_{0},S_{n}\mathbf{f}\rangle\in2\pi\mathbb{Z}$
for every period. Thus $\langle\boldsymbol{\theta}_{0},\mathbf{f}\rangle$
is arithmetic, contradicting independence for $\boldsymbol{\theta}_{0}\ne0$.

By the local expansion in \cite[Lemma 6.12]{KMcorrleation}, shrinking
$\delta$ gives 
\begin{equation}
\Re\mathbb{P}({\mathbf{z}}_{m}-i{\boldsymbol{\theta}})\le-c|{\boldsymbol{\theta}}|^{2}\qquad(m\in J,\ {\boldsymbol{\theta}}\in\Omega):\label{eq:gaussian}
\end{equation}
the uniformly bounded cubic remainder is absorbed by the common positive
quadratic term. Thus zero is isolated in the resonance group, which
is additive by (\ref{eq:res}), and only finitely many resonances
meet $\operatorname{supp}\widehat{u}(i\cdot)$. Choose disjoint small
neighborhoods $\boldsymbol{\theta}_{0}+\Omega$, including support-boundary
resonances. Shrinking $\Omega$ preserves Lemma~\ref{lem:zero}.

Let $M_{\boldsymbol{\theta}_{0}}$ multiply by $\omega_{\boldsymbol{\theta}_{0}}$.
Then 
\[
\mathcal{L}_{\langle{\mathbf{z}}_{m}-i\boldsymbol{\theta}_{0}-i{\boldsymbol{\xi}},{\mathbf{f}}\rangle}=e^{-i\beta_{\boldsymbol{\theta}_{0}}}M_{\boldsymbol{\theta}_{0}}\mathcal{L}_{\langle{\mathbf{z}}_{m}-i{\boldsymbol{\xi}},{\mathbf{f}}\rangle}M^{-1}_{\boldsymbol{\theta}_{0}}.
\]
The corresponding factor is $\widehat{u}(i(\boldsymbol{\theta}_{0}+{\boldsymbol{\xi}}))\omega_{\boldsymbol{\theta}_{0}}(\underline{z}_{p})\mathsf{h}_{{\mathbf{z}}_{m}-i{\boldsymbol{\xi}}}(\underline{z}_{p})\nu_{{\mathbf{z}}_{m}-i{\boldsymbol{\xi}}}(\omega^{-1}_{\boldsymbol{\theta}_{0}}\mathbf{1}_{p})$.
It is uniformly bounded and independent of $n$, as is the external
factor $e^{it\langle\boldsymbol{\theta}_{0}+{\boldsymbol{\xi}},{\mathbf{m}}\rangle}$.
Put $q_{m}({\boldsymbol{\xi}})=e^{-i\beta_{\boldsymbol{\theta}_{0}}+\mathbb{P}({\mathbf{z}}_{m}-i{\boldsymbol{\xi}})}$.
Then $|q_{m}({\boldsymbol{\xi}})|\le e^{-c|{\boldsymbol{\xi}}|^{2}}$
by (\ref{eq:gaussian}). Since $q_{m}(0)=e^{-i\beta_{\boldsymbol{\theta}_{0}}}\ne1$
is independent of $m$, compactness gives $|1-q_{m}({\boldsymbol{\xi}})|\ge\delta_{\boldsymbol{\theta}_{0}}>0$
on a common smaller neighborhood.

For a nonempty central range, let $N_{-},N_{+}$ be its smallest and
largest integers $n\ge k$. Geometric summation followed by Abel summation
gives 
\[
\left|\sum^{N_{+}}_{n=N_{-}}\frac{q_{m}({\boldsymbol{\xi}})^{n}}{n}\right|\le\frac{2|q_{m}({\boldsymbol{\xi}})|^{N_{-}}}{N_{-}|1-q_{m}({\boldsymbol{\xi}})|}\le\frac{C}{t}e^{-ct|{\boldsymbol{\xi}}|^{2}},\qquad\frac{C}{t}\int_{\mathbb{R}^{2}}e^{-ct|{\boldsymbol{\xi}}|^{2}}\,d{\boldsymbol{\xi}}\le Ct^{-2}.
\]
Here $N_{-}\ge c_{J}t$ by (\ref{eq:compact}); empty ranges contribute
zero. This treats each nonzero resonance. The summability estimate
in Section \ref{sec:transfer-operators} applies locally uniformly
when the imaginary parameters range over a bounded set and gives operator-norm
continuity there. On the remaining compact frequency set the spectral
radius is strictly less than one by \cite[Theorem 2.14]{Kessebohmer:2017ke}.
A finite cover and resolvent bounds then give a common power bound
$C\varrho^{n}$ with $\varrho<1$. Local spectral remainders satisfy
the same bound. Their period sums are at most $C\varrho^{N_{-}}/(N_{-}(1-\varrho))$,
hence exponentially small. Summing the finitely many contributions
proves (\ref{eq:nonzero}). 
\end{proof}

\bibliographystyle{amsalpha-author-sort}
\bibliography{BIB}

\end{document}